\documentclass[11pt,reqno]{amsart}

\makeatletter
\renewcommand{\subsection}{%
  \@startsection{subsection}{2}{\z@}%
    {.5\linespacing\@plus.7\linespacing}%
    {.35\linespacing}%
    {\normalfont\bfseries}}
\makeatother

\usepackage[T1]{fontenc}
\usepackage{lmodern}
\usepackage{mathtools,amssymb}
\usepackage{tikz-cd} 
\usepackage[hidelinks]{hyperref}
\usepackage{enumitem}

\theoremstyle{plain}
\newtheorem{theorem}{Theorem}[section]
\newtheorem{lemma}[theorem]{Lemma}
\newtheorem{proposition}[theorem]{Proposition}
\newtheorem{corollary}[theorem]{Corollary}
\theoremstyle{definition}
\newtheorem{definition}[theorem]{Definition}
\newtheorem{example}[theorem]{Example}
\theoremstyle{remark}
\newtheorem{remark}[theorem]{Remark}
\numberwithin{equation}{section}

\DeclareMathOperator{\GL}{GL}
\DeclareMathOperator{\SL}{SL}

\DeclareMathOperator{\diag}{diag}

\DeclareMathOperator{\id}{id}
\newcommand{\EE}{\mathrm{(ERS)}}
\newcommand{\ideal}[1]{\langle #1\rangle}

\title[Smith equivalence of bivariate polynomial matrices via fiber products]{Smith equivalence of bivariate polynomial matrices via fiber products}

\author{Dong Lu}
\address{School of Mathematics, Southwest Jiaotong University, Chengdu 610031, China}
\email{donglu@swjtu.edu.cn}

\author{Yuexi Yang}
\address{School of Mathematics, Southwest Jiaotong University, Chengdu 610031, China}
\email{yuexi9499@my.swjtu.edu.cn}

\author{Dingkang Wang}
\address{State Key Laboratory of Mathematical Sciences, Academy of Mathematics and Systems Science, Chinese Academy of Sciences, Beijing 100190, China; School of Mathematical Sciences, University of Chinese Academy of Sciences, Beijing 100049, China}
\email{dwang@mmrc.iss.ac.cn}

\date{} 
\thanks{Dong Lu is the corresponding author.}

\begin{document}

 \begin{abstract}
  If a bivariate polynomial matrix $F$ of positive rank $r$ is equivalent to its Smith normal form, then its $i$th reduced minors generate the unit ideal for each $i=1,\ldots,r$. The converse, asserted by Frost and Storey in 1978, fails in general. We prove that it holds over an arbitrary field whenever the highest determinantal divisor $d_r(F)$ has admissible support. This condition, introduced in this paper, depends only on the distinct irreducible factors of $d_r(F)$ and the associated quotient rings. Our proof uses fiber products to glue compatible elementary row operations. The theorem applies to rectangular and rank-deficient matrices and allows arbitrary multiplicities of the irreducible factors. It covers all previously known bivariate cases in which the form of $d_r(F)$ alone guarantees the converse. We also construct two new families of matrices, each containing examples whose highest determinantal divisors cannot be brought into any of these forms by a polynomial change of coordinates.
 \end{abstract}

\maketitle

\section{Introduction}\label{sec:intro}

 The Smith normal form was introduced by Smith in his study of integer linear equations and congruences \cite{Smith1861}. Over a principal ideal domain such as $k[x]$, where $k$ is a field, every matrix is equivalent to its Smith normal form. This form provides a complete classification of matrices up to unimodular equivalence and encodes fundamental algebraic invariants, including invariant factors and elementary divisors. These features make the Smith normal form an important tool in matrix theory. It is therefore natural to ask whether every multivariate polynomial matrix is equivalent to its Smith normal form.

 A bivariate polynomial matrix need not be equivalent to its Smith normal form. A necessary condition is that the reduced minors of each order up to the rank generate the unit ideal. In 1978, Frost and Storey \cite{Frost1978} asserted that this condition was also sufficient over $\mathbb{R}[x,y]$. Three years later, they gave a counterexample \cite{Frost1981}. Since then, researchers have sought classes of bivariate polynomial matrices for which the assertion holds.

 Set $\mathcal{R} = k[x,y]$ and let $F\in \mathcal{R}^{\ell \times m}$ have rank $r\geq 1$. Its highest determinantal divisor $d_r(F)$ equals the product of the nonzero invariant factors of $F$ and is invariant under unimodular equivalence. If $F$ is square and nonsingular, then $d_\ell(F)\doteq\det(F)$, where $\doteq$ denotes equality up to a unit. These properties suggest grouping matrices according to the form of $d_r(F)$. In which of these classes does Frost and Storey's assertion hold for every matrix?

 For a nonsingular $\ell \times \ell$ matrix $F$, Li et al. \cite{Li2019} proved that $F$ is equivalent to $\diag(I_{\ell-1},d_{\ell}(F))$ whenever $d_{\ell}(F)$ is irreducible in $k[x]$. Zheng et al. \cite{Zheng2024M} considered the case $d_{\ell}(F) \doteq g(x)^{r_1}(y-h(x))^{r_2}$, where $g$ is irreducible and $r_1,r_2\in\mathbb Z_{\geq 0}$. They proved that $F$ is equivalent to the same diagonal matrix if and only if its $(\ell-1)\times (\ell-1)$ minors generate the unit ideal. Recently, Lu and Tan \cite{LuTan2026} proved that Frost and Storey's assertion holds for matrices of positive rank with $d_r(F) \doteq f(x)(p(x)y-q(x))^N$, where $\gcd(p,q) = 1$ and $N\in\mathbb Z_{\geq 0}$. For related results in more than two variables, see \cite{Lin2006ISCAS,Liu2024The,Lu2027On} and the references therein.

 Even in two variables, determining precisely which forms of $d_r(F)$ guarantee Frost and Storey's assertion remains an open problem. Motivated by the above results, we seek a condition that depends only on the distinct irreducible factors of $d_r(F)$ and is invariant under polynomial changes of coordinates. This leads to the following notion of \emph{admissible support}.

 \begin{definition}\label{def:admissible}
  Let $p_1,\ldots,p_s\in \mathcal{R}$ be pairwise nonassociate irreducible polynomials, where $s \geq 0$. Set $q_{j}=p_1\cdots p_{j}$ for $1\leq j \leq s$. The ordered list $(p_1,\ldots,p_s)$ is \emph{admissible} if the following conditions hold:
  \begin{enumerate}[label=(\roman*)]
   \item for each $j = 1,\ldots,s$, the ring $\mathcal{D}_j=\mathcal{R}/\ideal{p_j}$ is a Euclidean domain;

   \item for each $j= 2,\ldots,s$, the ring $\mathcal{C}_j=\mathcal{R}/\ideal{q_{j-1},p_j}$ is either the zero ring or a field;

   \item whenever $\mathcal{C}_j$ is a field, the canonical quotient map $\varepsilon_j:\mathcal{D}_j\twoheadrightarrow \mathcal{C}_j$ admits a ring section $\sigma_j:\mathcal{C}_j\hookrightarrow \mathcal{D}_j$ with $\varepsilon_j\sigma_j=\id_{\mathcal{C}_j}$.
  \end{enumerate}
  A nonzero polynomial has \emph{admissible support} if its distinct irreducible factors admit an admissible ordering. The empty list is admissible, so every nonzero constant has admissible support.
 \end{definition}

 We write $\sim$ for unimodular equivalence, $S_F$ for the Smith normal form of $F$, and $J_i(F)$ for the ideal generated by the $i$th reduced minors of $F$; the precise definitions are recalled in Section~\ref{sec:prelim}. We can now state our main theorem.

 \begin{theorem}\label{thm:main}
  Let $F\in \mathcal{R}^{\ell\times m}$ have rank $r$, where $1\leq r \leq \min\{\ell,m\}$. If $d_r(F)$ has admissible support, then
  \begin{equation}\label{eq:criterion}
   F\sim S_F\quad\Longleftrightarrow\quad J_i(F)=\mathcal{R}\quad(1\leq i\leq r).
  \end{equation}
 \end{theorem}

 To the best of our knowledge, Theorem~\ref{thm:main} covers all previously known bivariate cases in which the form of $d_r(F)$ alone guarantees Frost and Storey's assertion. We construct two further families of highest determinantal divisors with admissible support, one based on polynomial substitution and the other on products of explicitly defined irreducible factors. Each family contains examples that cannot be brought into any of the previously known forms by a polynomial change of coordinates. These two constructions illustrate how further classes of matrices can be obtained by identifying new admissible supports.

 The main new ingredient in our proof is the \emph{elementary row-selection property}, abbreviated as $\EE$ (Definition~\ref{def:E}). A ring has property $\EE$ if every square matrix of size at least two whose entries generate the unit ideal can be transformed by elementary row operations into a matrix whose first row is unimodular. We establish this property for Euclidean domains and show that it is preserved under finite direct products and under fiber products with suitable ring sections. Ring sections allow us to combine compatible elementary row operations on the two components of each fiber product. Iterating these constructions along an admissible ordering yields property $\EE$ for the quotient of $\mathcal R$ by the product of the distinct irreducible factors of $d_r(F)$. In the nonsingular square case, we apply property $\EE$ to obtain elementary row operations over this quotient ring and lift them to $\mathcal R$. The Quillen-Suslin theorem then allows us to split off the first invariant factor and proceed by induction on the matrix size. Finally, the ZLP factorization theorem extends the result to rectangular and rank-deficient matrices.

 The remainder of the paper is organized as follows. Section~\ref{sec:prelim} introduces the basic notions and preliminary results used in the paper. Section~\ref{sec:tools} collects the matrix and ring-theoretic results needed for the proof. Section~\ref{sec:main} proves Theorem~\ref{thm:main}. Section~\ref{sec:structures} presents known and new families of highest determinantal divisors with admissible support. Section~\ref{sec:conclusion} gives concluding remarks.

\section{Preliminaries}\label{sec:prelim}

\subsection{Conventions and notation}\label{sec:conventions}

 All rings in this paper are commutative with identity, and all ring homomorphisms preserve the identity. The zero ring, in which $0=1$, is allowed as a quotient ring. Every ring has a unique unital homomorphism to the zero ring, whereas a unital homomorphism from the zero ring to a nonzero ring does not exist. A Euclidean domain is a nonzero domain admitting a Euclidean function.

 Throughout, $k$ denotes a field and $\mathcal{R}=k[x,y]$ denotes the polynomial ring in two variables $x,y$ over $k$. Then $\mathcal{R}$ is a unique factorization domain, with group of units $\mathcal{R}^{\times}=k^{\times}$. Consequently, every finite set of polynomials in $\mathcal{R}$, not all of which are zero, has a greatest common divisor (gcd), which is unique up to multiplication by an element of $k^{\times}$. Fix a monomial order on $\mathcal{R}$, and normalize each such gcd to be monic, i.e., to have leading coefficient $1$. For $f,g\in \mathcal{R}$, we write $f\doteq g$ if $f=cg$ for some $c\in k^\times$; in this case $f$ and $g$ are called \emph{associates}.

 For elements $a_1,\ldots,a_t$ of a ring $\mathcal{A}$, we denote the ideal they generate by $\ideal{a_1,\ldots,a_t}_{\mathcal{A}}$ and omit the subscript when the ring is clear. A row $(a_1,\ldots,a_t)$ over $\mathcal A$ is \emph{unimodular} if $\langle a_1,\ldots,a_t\rangle_{\mathcal A}=\mathcal A$. Ideals $I,J$ of $\mathcal A$ are \emph{comaximal} if $I+J=\mathcal A$. For an ideal $K$ of $\mathcal{A}$, the quotient ring $\mathcal{A}/K$ consists of the classes $a+K$, and the identity is $1_{\mathcal{A}}+K$. $K$ is prime exactly when $\mathcal{A}/K$ is a domain, and maximal exactly when $\mathcal{A}/K$ is a field (see \cite[Chapter~1]{AtiyahMacdonald1969}).

 For positive integers $\ell,m$, $\mathcal{R}^{\ell\times m}$ is the set of $\ell\times m$ polynomial matrices over $\mathcal{R}$. For $F\in\mathcal{R}^{\ell\times m}$, the transpose of $F$ is denoted by $F^{\mathsf T}$, and the rank of $F$ is its rank over $k(x,y)$. Suppose that $F$ has rank $r$, where $1 \leq r \leq \min\{\ell,m\}$. Let $\mathcal{M}_i(F)$ be the finite set of all the $i\times i$ minors of $F$. For $1\leq i\leq r$, define
 \[ I_i(F)=\ideal{f:f\in\mathcal{M}_i(F)},\quad d_i(F)=\gcd(\mathcal{M}_i(F)). \]
 Here, we adopt the convention that $d_0(F)=1$. The ideal $I_i(F)$ is the $i$th determinantal ideal, and $d_i(F)$ is the $i$th determinantal divisor, with the monic normalization above.

 \begin{definition}[Reduced minors, {\cite[Definition~2]{Lin1999Notes}}]\label{def:reduced}
  Let $F\in\mathcal{R}^{\ell\times m}$ have rank $r$, where $1 \leq r \leq \min\{\ell,m\}$. For $1\leq i\leq r$, the $i$th \emph{reduced minors} of $F$ are the polynomials $f/d_i(F)$, where $f$ runs over $\mathcal{M}_i(F)$. The ideal they generate, denoted by
  \[ J_i(F)=\ideal{f/d_i(F):f\in\mathcal{M}_i(F)}, \]
  is called the $i$th reduced-minor ideal of $F$.
 \end{definition}

 In particular, $I_i(F)=d_i(F)\,J_i(F)$ for $i=1,\ldots,r$. For $i>r$, we set $I_i(F)=0$ and leave $J_i(F)$ undefined.

\subsection{Smith equivalence of polynomial matrices}\label{sec:smith}

 A square matrix over a ring $\mathcal{A}$ is called \emph{unimodular} if its determinant is a unit of $\mathcal{A}$. We denote by $\GL_n(\mathcal{A})$ the group of $n\times n$ unimodular matrices over $\mathcal{A}$. Over $\mathcal{R}$, a matrix is unimodular if and only if its determinant is a nonzero constant. Two matrices $F,G\in\mathcal{R}^{\ell\times m}$ are \emph{equivalent}, written $F\sim G$, if
 \[ F=UGV \text{ for some }U\in\GL_\ell(\mathcal{R}) \text{ and } V\in\GL_m(\mathcal{R}). \]

 If $F\sim G$ as above, the Cauchy-Binet formula (see \cite[Section~0.8.7]{Roger2013}) expresses each $i\times i$ minor of $F$ as an $\mathcal{R}$-linear combination of the $i\times i$ minors of $G$. Hence $I_i(F)\subseteq I_i(G)$. The reverse inclusion follows by applying the same argument to $G=U^{-1}FV^{-1}$. Thus, for $1\leq i\leq r$,
 \[ I_i(F)=I_i(G),\quad d_i(F)=d_i(G), \quad J_i(F)=J_i(G), \]
 where $r$ is the rank of $F$ (or $G$). Consequently, the determinantal ideals, determinantal divisors, and reduced-minor ideals are invariants under matrix equivalence.

 \begin{definition}[Smith normal form]\label{def:smith}
  Let $F\in\mathcal{R}^{\ell\times m}$ have rank $r$, where $1 \leq r \leq \min\{\ell,m\}$. Set
  \[ \delta_i(F)=\frac{d_i(F)}{d_{i-1}(F)} \text{ for } i=1,\ldots,r. \]
  Each $\delta_i(F) \in \mathcal{R}$ is called the $i$th invariant factor of $F$. The \emph{Smith normal form} of $F$ is
  \[ S_F = \begin{pmatrix} \diag(\delta_1(F),\ldots,\delta_r(F)) & 0_{r\times (m-r)}  \\ 0_{(\ell-r)\times r} & 0_{(\ell-r)\times (m-r)} \end{pmatrix}. \]
 \end{definition}

 By \cite[Theorem~3.1]{LiChenLiu2025}, the invariant factors are well defined and satisfy the divisibility chain
 \[ \delta_1(F)\mid\delta_2(F)\mid\cdots\mid\delta_r(F). \]
 The monic normalization ensures that all $\delta_i(F)$, and hence $S_F$, are uniquely determined once the monomial order is fixed.

 The form of $S_F$ immediately gives $J_i(S_F) = \mathcal{R}$ for all $1\leq i \leq r$. It follows that
 \begin{equation}\label{eq:necessary}
  F\sim S_F \quad\Longrightarrow \quad J_i(F)=\mathcal{R}\quad(1\leq i \leq r).
 \end{equation}
 However, the converse of \eqref{eq:necessary} does not hold in general. We therefore seek structural conditions on $F$, expressed in terms of $d_r(F)$, under which the converse holds. Such a condition is formulated in Definition~\ref{def:admissible} and Theorem~\ref{thm:main} of the Introduction.

\subsection{Admissible support: ring sections and examples}\label{sec:admissible-examples}

 Condition (iii) of Definition~\ref{def:admissible} involves ring sections of canonical quotient maps. We recall this notion before illustrating admissible support with two examples.

 \begin{definition}[Ring section, {\cite[Definition~2.3]{KeshariSharma2022}}]\label{def:section}
  Let $\mathcal{C}, \mathcal{D}$ be rings. A surjective ring homomorphism $\varepsilon:\mathcal{D}\twoheadrightarrow\mathcal{C}$ has a \emph{ring section} if there exists an injective ring homomorphism $\sigma:\mathcal{C}\hookrightarrow\mathcal{D}$ such that $\varepsilon\sigma=\id_{\mathcal{C}}$.
 \end{definition}

 The ring section $\sigma$ identifies $\mathcal{C}$ with the subring $\sigma(\mathcal{C})$ of $\mathcal{D}$. For every $c\in \mathcal{C}^\times$, we have $\sigma(c)\sigma(c^{-1})=\sigma(1_{\mathcal{C}})=1_{\mathcal{D}}$. Consequently, if $\mathcal{C}$ is a field, then every nonzero element of $\sigma(\mathcal{C})$ is a unit of $\mathcal{D}$. The ring section identity is expressed by the commutative triangle
 \[\begin{tikzcd}[row sep=large,column sep=large] \mathcal{C} \arrow[r,hook,"\sigma"] \arrow[dr,"\id_{\mathcal{C}}"'] & \mathcal{D} \arrow[d,two heads,"\varepsilon"] \\ & \mathcal{C}.\end{tikzcd}\]
 The existence of a ring section is an additional hypothesis; it does not follow from surjectivity.

 The first example shows that admissibility depends on the ordering of the irreducible factors.

 \begin{example}
  Let $f=x^2(x-1)^3y^4$. The distinct irreducible factors of $f$ are $x,x-1,y$. Consider the ordering $(p_1,p_2,p_3)=(x,y,x-1)$. The corresponding quotient rings are
  \[
     \mathcal{D}_1=\mathcal R/\langle x\rangle\cong k[y],\qquad
     \mathcal{D}_2=\mathcal R/\langle y\rangle\cong k[x],\qquad
     \mathcal{D}_3=\mathcal R/\langle x-1\rangle\cong k[y].
  \]
  Each $\mathcal{D}_j$ is a Euclidean domain, so condition (i) holds. For $j=2$, we have $q_1=p_1=x$, and hence
  \[\mathcal{C}_2=\mathcal R/\langle x,y\rangle\cong k.\]
  For $j=3$, we have $q_2=p_1p_2=xy$. Since $\langle xy,x-1\rangle=\langle y,x-1\rangle$, we obtain
  \[\mathcal{C}_3=\mathcal R/\langle xy,x-1\rangle=\mathcal R/\langle y,x-1\rangle\cong k.\]
  Thus condition (ii) holds. Under these identifications, the canonical quotient maps are
  \[\begin{aligned}\varepsilon_2 &: k[x]\longrightarrow k,& h(x)&\longmapsto h(0),\\ \varepsilon_3 &: k[y]\longrightarrow k, & g(y)&\longmapsto g(0).\end{aligned}\]
  Both admit the constant-polynomial inclusions as ring sections:
  \[
    \sigma_2:k\longrightarrow k[x],\quad c\longmapsto c,
    \qquad
    \sigma_3:k\longrightarrow k[y],\quad c\longmapsto c.
  \]
  Since evaluation fixes every constant polynomial, we obtain $\varepsilon_j\sigma_j=\operatorname{id}_{\mathcal{C}_j}$ for $j=2,3$. This verifies condition (iii), and therefore $(x,y,x-1)$ is admissible.

  Consider another ordering $(p'_1,p'_2,p'_3)=(x,x-1,y)$. For $j=2$, we have
  \[\mathcal{C}'_2=\mathcal R/\langle x,x-1\rangle=0.\]
  For $j=3$, we have
  \[\mathcal{C}'_3=\mathcal R/\langle x(x-1),y\rangle \cong k[x]/\langle x(x-1)\rangle \cong k\times k,\]
  where the last isomorphism follows from the Chinese remainder theorem \cite[Proposition~1.10]{AtiyahMacdonald1969}. Since $k\times k$ is neither the zero ring nor a field, condition (ii) fails.

  Consequently, $f$ has admissible support, although the latter ordering is not admissible.
 \end{example}

 The following example shows that condition (i) of Definition~\ref{def:admissible} alone does not suffice for the criterion in Theorem~\ref{thm:main}.

 \begin{example}
  Let
  \[ F=\begin{pmatrix}x&1+y\\0&x-y^2\end{pmatrix}\in\mathcal{R}^{2\times2}. \]
  A direct computation yields $\det(F) = x(x-y^2)$. The distinct irreducible factors of $\det(F)$ are $x$ and $x-y^2$. The quotients $\mathcal{D}_1 = \mathcal{R}/\langle x\rangle$ and $\mathcal{D}_2 = \mathcal{R}/\langle x-y^2\rangle$ are both isomorphic to $k[y]$. However, the quotient
  \[\mathcal{R}/\langle x,x-y^2\rangle\cong k[y]/\langle y^2\rangle\]
  is neither the zero ring nor a field. Hence condition (i) of Definition~\ref{def:admissible} holds for either ordering, but condition (ii) fails. Since $1=x+(1-y)(1+y)-(x-y^2)$, we have $I_1(F)=\mathcal{R}$. Thus $d_1(F)=1$ and $J_1(F)=\mathcal{R}$. Moreover, $d_2(F) \doteq \det(F)$ and $J_2(F)=\mathcal{R}$. The Smith normal form of $F$ is $S_F = \diag(1,d_2(F))$. We now prove that $F\not\sim S_F$.

  Suppose that $UFV=S_F$ for some $U,V\in\GL_2(\mathcal{R})$. Let $(a,b)$ be the first row of $U$, where $a,b\in \mathcal{R}$. Since $UF = S_FV^{-1}$ and the first diagonal entry of $S_F$ is $1$,  the row
  \[\bigl(ax,\ a(1+y)+b(x-y^2)\bigr)\]
  is the first row of $V^{-1}$ and is therefore unimodular over $\mathcal{R}$. Substituting $x=y^2$ gives a unimodular row
  \[ a(y^2,y)\bigl(y^2,1+y\bigr)\quad\text{over }k[y]. \]
  Consequently, $a(y^2,y)=c_1\in k^\times$. Substituting $x=0$ instead gives
  \[ a(0,y)(1+y)-b(0,y)y^2=c_2 \quad\text{in }k[y]. \]
  Then $c_2\in k^\times$. Since $a(0,y)\equiv a(y^2,y)=c_1\pmod{y^2}$, we obtain $c_2\equiv c_1(1+y)\pmod{y^2}$. Comparing the coefficients of $y$ gives $c_1=0$, a contradiction. Therefore $F\not\sim S_F$, even though $J_i(F) = \mathcal{R}$ for $i=1,2$.
 \end{example}

\section{Matrix and ring-theoretic tools}\label{sec:tools}

 The proof of Theorem~\ref{thm:main} uses two technical ingredients: matrix reductions and the combination of elementary row operations over direct products and fiber products. Sections~\ref{sec:elementary} and \ref{sec:products} develop these ingredients in turn.

\subsection{Elementary matrices and the Quillen-Suslin theorem}\label{sec:elementary}

 For a ring $\mathcal{B}$ and an integer $n\geq2$, the special linear group over $\mathcal{B}$ is defined by
 \[ \SL_n(\mathcal{B}) = \{ U \in \mathcal{B}^{n\times n} : \det(U) = 1_{\mathcal{B}}\}. \]
 It is a subgroup of $\GL_n(\mathcal{B})$. Let $E_n(\mathcal{B})$ denote the subgroup of $\GL_n(\mathcal{B})$ generated by the elementary matrices of the third kind
 \[ e_{ij}(b)=I_{n,\mathcal{B}}+bE_{ij}, \quad 1 \leq i \neq j \leq n, \quad b \in \mathcal{B}, \]
 where $I_{n,\mathcal{B}}$ is the $n\times n$ identity matrix over $\mathcal{B}$, and $E_{ij}\in \mathcal{B}^{n\times n}$ is the matrix unit, with $1_{\mathcal{B}}$ in position $(i,j)$ and zeros elsewhere. Since $\det(e_{ij}(b)) = 1_{\mathcal{B}}$, we have $E_n(\mathcal{B}) \subseteq \SL_n(\mathcal{B})$. If $\mathcal{B}$ is a polynomial ring over a field, Suslin's stability theorem \cite[Corollary~6.7]{Suslin1977} yields $ E_n(\mathcal{B}) = \SL_n(\mathcal{B})$ for $n \geq 3$. For a Euclidean domain, the same equality holds for $n \geq 2$, as shown in the following lemma.

 \begin{lemma}\label{lem:SL}
  If $\mathcal{B}$ is a Euclidean domain, then $E_n(\mathcal{B})=\SL_n(\mathcal{B})$ for every $n\geq2$.
 \end{lemma}

 This result appears as an exercise in \cite[Chapter~III, Exercise~1.5]{Weibel2013}. For completeness, we give a proof.

 \begin{proof}
  Since all computations are carried out in $\mathcal{B}$, we omit the subscript $\mathcal{B}$ for the sake of simplicity. For instance, we write $1$ for $1_{\mathcal{B}}$, and similarly omit the subscripts for ideals.

  Since $E_n(\mathcal{B}) \subseteq \SL_n(\mathcal{B})$, it remains to show that any $U\in \SL_n(\mathcal{B})$ can be reduced to the identity matrix $I_{n,\mathcal{B}}$ using only elementary row and column operations of the third kind. We write $\vec{r}_i$ and $\vec{c}_j$ for the $i$th row and the $j$th column of the current matrix, respectively.

  We first establish two $2\times 2$ matrix identities. For any $u\in \mathcal{B}^\times$, set
  \begin{equation*}\label{eq:diag-ident-1}
   w(u)=e_{12}(u)\,e_{21}(-u^{-1})\,e_{12}(u) = \begin{pmatrix}0&u\\-u^{-1}&0\end{pmatrix}.
  \end{equation*}
  Thus $w(u)\in E_2(\mathcal{B})$, and direct multiplication gives
  \begin{equation*}\label{eq:diag-ident-2}
   \diag(u,u^{-1}) = w(u)\, w(-1).
  \end{equation*}
  It follows that $\diag(u,u^{-1}) \in E_2(\mathcal{B})$. Embedding these factorizations in the same pair of row and column positions gives elements of $E_n(\mathcal{B})$. In particular, the embedded $w(-1)$ acts on rows $i,j$ by $(\vec{r}_i,\vec{r}_j) \mapsto (-\vec{r}_j,\vec{r}_i)$, and the embedded $\diag(u,u^{-1})$ multiplies these rows by $u$ and $u^{-1}$, respectively. Therefore, both operations are finite sequences of row additions.

  Let $(a_1,\ldots,a_n)^{\mathsf T}$ be the first column of $U$. Since $\det(U)=1$, we have $\langle a_1,\ldots,a_n\rangle=\mathcal{B}$. Let
  \[\zeta:\mathcal{B}\setminus\{0\}\to\mathbb Z_{\ge0}\]
  be a Euclidean function. Suppose that two current entries of this column, in rows $i,j$, are $f,g$, with $g\ne0$. Choose $p,q\in\mathcal{B}$ such that $f=pg+q$, where $q=0$ or $\zeta(q)<\zeta(g)$. A row addition followed by the signed interchange above gives
  \[
    \begin{pmatrix}f\\g\end{pmatrix}
     \xrightarrow{\ \vec{r}_i\leftarrow \vec{r}_i-p\vec{r}_j\ }
    \begin{pmatrix}q\\g\end{pmatrix}
     \xrightarrow{\ (\vec{r}_i,\vec{r}_j)\leftarrow(-\vec{r}_j,\vec{r}_i)\ }
    \begin{pmatrix}-g\\q\end{pmatrix}.
  \]
  Repeat this step while the second entry is nonzero. The Euclidean value of that entry strictly decreases at every nonterminal step, so the process ends with a pair $(h,0)^{\mathsf T}$. If the second entry is already zero, no operation is needed. Applying this procedure successively to row pairs $(1,2),\ldots,(1,n)$ reduces the first column to $(v,0,\ldots,0)^{\mathsf T}$. All these operations are invertible over $\mathcal{B}$ and preserve the ideal generated by the column entries. Consequently,
  \[\langle v\rangle =\langle a_1,\ldots,a_n\rangle = \mathcal{B}, \quad v\in\mathcal{B}^\times.\]
  Left-multiplying by $\diag(v^{-1},v,1,\ldots,1)\in E_n(\mathcal{B})$ normalizes $(v,0,\ldots,0)^{\mathsf T}$ to the first standard column $(1,0,\ldots,0)^{\mathsf T}$. Write the first row of the resulting matrix as $(1,b_2,\ldots,b_n)$ and its columns as $\vec{c}_1,\ldots,\vec{c}_n$. The column additions
  \[\vec{c}_j\leftarrow \vec{c}_j-b_j\vec{c}_1,\quad j=2,\ldots,n,\]
  clear its remaining entries without changing the first column or the lower-right block. Thus there exist $P,Q\in E_n(\mathcal{B})$ such that
  \[ PUQ=\diag(1,U') =\begin{pmatrix}1&0_{1\times(n-1)}\\ 0_{(n-1)\times 1}&U'\end{pmatrix},\]
  where $U'\in\mathcal{B}^{(n-1)\times(n-1)}$. Since $\det(P)=\det(Q)=1$, we also have $\det(U')=1$.

  Finally, we proceed by induction on $n$. For $n=2$, $U'$ is a $1\times1$ matrix with determinant $1$, so $U'=(1)$. Hence $U=P^{-1}Q^{-1}\in E_2(\mathcal{B})$. For $n\ge3$, the inductive hypothesis implies that $U'\in E_{n-1}(\mathcal{B})$. Embedding each elementary factor of $U'$ in the lower-right block shows that $\diag(1,U')\in E_n(\mathcal{B})$. Therefore,
  \[ U=P^{-1}\diag(1,U')Q^{-1}\in E_n(\mathcal{B}). \]
 \end{proof}

 \begin{definition}[\cite{Youla1979Notes}]\label{def_ZLP}
  Let $F\in \mathcal{R}^{\ell\times m}$ have full row rank, where $\ell \leq m$. Then $F$ is said to be \emph{zero left prime} (ZLP) if $I_\ell(F)=\mathcal{R}$.
 \end{definition}

 We recall the Quillen-Suslin theorem and its matrix analogue for ZLP matrices.

 \begin{theorem}[Quillen-Suslin theorem, \cite{Quillen1976,Suslin1976}]\label{thm:QS}
  Every finitely generated projective module over $\mathcal{R}$ is free. In particular, if $F\in \mathcal{R}^{\ell\times m}$ is ZLP, then there exists $V\in\GL_m(\mathcal{R})$ such that $FV=(I_\ell,0_{\ell\times (m-\ell)})$.
 \end{theorem}

 Lin and Bose \cite{Lin2001Conjecture} proposed a generalization of Serre's conjecture. Using the Quillen-Suslin theorem, Wang and Feng \cite{Wang2004} solved this problem, and the result is now known as the ZLP factorization theorem.

 \begin{theorem}[ZLP factorization theorem, \cite{Wang2004}]\label{thm:LinBose}
  Let $F\in \mathcal{R}^{\ell\times m}$ have rank $r$, where $1\leq r \leq \ell \leq m$. If $J_r(F)=\mathcal{R}$, then there are $G\in \mathcal{R}^{\ell\times r}$ and $H\in \mathcal{R}^{r\times m}$ such that $F=GH$, where $H$ is ZLP.
 \end{theorem}

 Theorems \ref{thm:QS} and \ref{thm:LinBose} give the following reduction of rectangular and rank-deficient matrices to nonsingular square blocks.

 \begin{lemma}\label{lem:rectangular}
  Let $F\in \mathcal{R}^{\ell\times m}$ have rank $r$, where $1\leq r \leq \ell \leq m$. If $J_r(F)=\mathcal{R}$, then $F$ is equivalent to a matrix with a nonsingular $r\times r$ block $M$ and zeros elsewhere. Moreover,
  \[d_i(M)=d_i(F) \text{ and } J_i(M)=J_i(F) \text{ for } i=1,\ldots,r.\]
 \end{lemma}

 \begin{proof}
  By Theorem~\ref{thm:LinBose}, there are $G\in \mathcal{R}^{\ell\times r}$ and $H\in \mathcal{R}^{r\times m}$ such that $F=GH$, where $H$ is ZLP. Theorem~\ref{thm:QS} gives $V\in\GL_m(\mathcal{R})$ with $HV=(I_r,0_{r\times (m-r)})$, so $FV=(G, 0_{\ell\times (m-r)})$. Equivalence preserves reduced-minor ideals, and adjoining zero columns does not change the nonzero minors. Hence $J_r(G)=J_r(FV)=J_r(F)=\mathcal{R}$. Since $J_r(G^{\mathsf T})=J_r(G)=\mathcal{R}$, apply Theorem~\ref{thm:LinBose} to $G^{\mathsf T}$ to obtain $G^{\mathsf T}=G_1G_2$, where $G_1\in \mathcal{R}^{r\times r}$ and $G_2\in \mathcal{R}^{r\times\ell}$ is ZLP. Choose $W\in\GL_\ell(\mathcal{R})$ with $G_2W=(I_r,0_{r\times (\ell-r)})$. Thus $G^{\mathsf T}W=(G_1,0_{r\times (\ell-r)})$ and $W^{\mathsf T}G=\begin{pmatrix}G_1^{\mathsf T}\\0_{(\ell-r)\times r}\end{pmatrix}$. Then
  \[ W^{\mathsf T}FV=\begin{pmatrix}G_1^{\mathsf T}&0_{r\times (m-r)}\\0_{(\ell-r)\times r}&0_{(\ell-r)\times (m-r)}\end{pmatrix}, \]
  where $G_1$ is nonsingular because $F$ has rank $r$. Take $M=G_1^{\mathsf T}$. Then $d_i(M)=d_i(F)$ and $J_i(M)=J_i(F)$ for $i=1,\ldots,r$.
 \end{proof}

 When $\ell > m$, applying Lemma~\ref{lem:rectangular} to $F^{\mathsf T}$ and transposing the resulting equivalence gives the same reduction for $F$.

\subsection{Direct products and fiber products}\label{sec:products}

 We study direct products and fiber products and describe unimodular rows and elementary matrices over them.

 \begin{definition}[Direct product, {\cite[Section~0.1]{Eisenbud1995}}]\label{def:product}
  Let $\mathcal{A}, \mathcal{B}$ be rings. The \emph{direct product} of $\mathcal{A}$ and $\mathcal{B}$ is the set $\mathcal{A}\times \mathcal{B}$ of ordered pairs, with componentwise addition and multiplication, and identity $(1_{\mathcal{A}},1_{\mathcal{B}})$.
 \end{definition}

 By pairing corresponding entries, an $\ell\times m$ matrix over $\mathcal A\times\mathcal B$ is identified with a pair of $\ell\times m$ matrices over the two rings:
 \[ \bigl((a_{ij},b_{ij})\bigr)_{\ell\times m}\longleftrightarrow \bigl((a_{ij})_{\ell\times m},(b_{ij})_{\ell\times m}\bigr). \]
 This identification respects addition and all conformable matrix products. Under this identification, for $n \geq 2$, $1\leq i \neq j \leq n$, and $(a,b)\in \mathcal A\times\mathcal B$, we have
 \[ I_{n, \mathcal A\times\mathcal B} = (I_{n, \mathcal A}, I_{n, \mathcal B}), \quad e_{ij}((a,b)) = (e_{ij}(a), e_{ij}(b)).\]
 This description naturally extends to finite direct products. Since ring homomorphisms act entrywise on matrices, the coordinate projections yield the following consequence.

 \begin{lemma}\label{prelim:product}
  Let $\mathcal{G}=\prod_{t=1}^s \mathcal{G}_t$, where $s\geq1$ and $\mathcal{G}_1,\ldots, \mathcal{G}_s$ are rings.
  \begin{enumerate}[label=\textup{(\roman*)}]
   \item A row over $\mathcal{G}$ is unimodular if and only if all its component rows are unimodular.

   \item For every $n\geq2$, the coordinate projections induce a group isomorphism
         \[E_n(\mathcal{G})\cong\prod_{t=1}^s E_n(\mathcal{G}_t).\]
  \end{enumerate}
 \end{lemma}

 \begin{proof}
  (i) Let $\pi_t:\mathcal{G}\to\mathcal{G}_t$ be the coordinate projection, where $t=1,\ldots,s$. Let $\vec v=(\tilde{v}_1,\ldots,\tilde{v}_m)$ be a row over $\mathcal{G}$, where $\tilde{v}_i=(v_{1i},\ldots,v_{si})\in \mathcal{G}$ and $v_{ti}\in \mathcal{G}_t$ for $1\leq i \leq m$. If $\vec v$ is unimodular, there exist $\tilde{u}_1,\ldots,\tilde{u}_m\in \mathcal{G}$ such that $\sum_{i=1}^{m} \tilde{u}_i \tilde{v}_i = 1_{\mathcal{G}}$. Applying $\pi_t$ to this equation gives $\sum_{i=1}^{m} \pi_t(\tilde{u}_i) v_{ti} = 1_{\mathcal{G}_t}$, so every component row is unimodular. Conversely, if the component rows are unimodular, choose $c_{ti}\in\mathcal{G}_t$ such that $\sum_{i=1}^m c_{ti}v_{ti}=1_{\mathcal{G}_t}$ for each $t$. Then
  \[\sum_{i=1}^m(c_{1i},\ldots,c_{si})\tilde{v}_i=(1_{\mathcal{G}_1},\ldots,1_{\mathcal{G}_s})=1_{\mathcal{G}},\]
  so $\vec v$ is unimodular over $\mathcal{G}$.

  (ii) Since each $\pi_t$ maps an elementary matrix $e_{ij}(c)$ (for $c\in \mathcal{G}$) to $e_{ij}(\pi_t(c))$, these maps induce a group homomorphism
  \[\Phi:E_n(\mathcal{G})\longrightarrow\prod_{t=1}^s E_n(\mathcal{G}_t),\qquad L\longmapsto\bigl(\pi_1(L),\ldots,\pi_s(L)\bigr).\]
  If $\Phi(L)$ is the identity, then $\pi_t(L) = I_{n,\mathcal{G}_t}$ for all $t$. This implies that all components of every entry of $L-I_{n,\mathcal{G}}$ vanish. Hence $L=I_{n,\mathcal{G}}$, so $\Phi$ is injective.

  For $a\in\mathcal{G}_t$, let $a^{(t)}\in\mathcal{G}$ have $t$th component $a$ and all other components zero. For $1\leqslant\nu\leqslant s$, we have
  \[\pi_\nu\bigl(e_{ij}(a^{(t)})\bigr)=\begin{cases} e_{ij}(a),&\nu=t,\\ I_{n,\mathcal{G}_\nu},&\nu\neq t. \end{cases}\]
  Given $L_t\in E_n(\mathcal{G}_t)$, express $L_t$ as a finite product of elementary matrices in $E_n(\mathcal{G}_t)$. Replacing each coefficient $a$ in this factorization by $a^{(t)}$ yields a matrix $\widetilde L_t\in E_n(\mathcal{G})$ whose $t$th component is $L_t$ and whose other components are identity matrices. Consequently,
  \[ \Phi(\prod_{t=1}^s \widetilde L_t)=(L_1,\ldots,L_s), \]
  which proves surjectivity.
 \end{proof}

 \begin{definition}[Fiber product, {\cite[Section~4.1]{Aschenbrenner2020}}]\label{def:fiber-product}
  Let $\mathcal{A}, \mathcal{B}, \mathcal{C}$ be rings. Given two ring homomorphisms $\varphi:\mathcal{A}\to \mathcal{C}$ and $\varepsilon:\mathcal{B}\to \mathcal{C}$, their \emph{fiber product} is
  \[ \mathcal{S}=\mathcal{A}\times_{\mathcal{C}} \mathcal{B}=\{(a,b)\in \mathcal{A}\times \mathcal{B}:\varphi(a)=\varepsilon(b)\}, \]
  with the induced componentwise operations and identity $(1_{\mathcal{A}},1_{\mathcal{B}})$.
 \end{definition}

 The compatibility condition is preserved under ring operations, and $\varphi(1_{\mathcal{A}})=1_{\mathcal{C}}=\varepsilon(1_{\mathcal{B}})$. Thus $\mathcal{S}$ is a subring of $\mathcal{A}\times\mathcal{B}$ containing the same identity. The coordinate projections
 \[\pi_{\mathcal A}:\mathcal S\to\mathcal A,\quad(a,b)\mapsto a, \qquad \pi_{\mathcal B}:\mathcal S\to\mathcal B,\quad(a,b)\mapsto b,\]
 are ring homomorphisms. By the definition of $\mathcal S$, we have $\varphi\pi_{\mathcal A}=\varepsilon\pi_{\mathcal B}$; equivalently, the following diagram commutes:
 \[\begin{tikzcd}[column sep=large,row sep=large] \mathcal S=\mathcal A\times_{\mathcal C}\mathcal B \arrow[r,"\pi_{\mathcal A}"]\arrow[d,"\pi_{\mathcal B}"'] &\mathcal A\arrow[d,"\varphi"]\\
 \mathcal B\arrow[r,"\varepsilon"']&\mathcal C. \end{tikzcd}\]
 If $\varepsilon$ is surjective, then $\pi_{\mathcal A}$ is surjective because each $a\in\mathcal A$ admits a $b\in\mathcal B$ with $\varepsilon(b)=\varphi(a)$. Similarly, surjectivity of $\varphi$ implies that of $\pi_{\mathcal B}$.

 \begin{remark}[Fiber products and pullbacks]\label{rem:pullback}
  The fiber product in Definition~\ref{def:fiber-product}, together with its coordinate projections, is a \emph{pullback} of $\varphi$ and $\varepsilon$. For any ring $\mathcal D$ and ring homomorphisms $\alpha:\mathcal D\to\mathcal A$ and $\beta:\mathcal D\to\mathcal B$ satisfying $\varphi\alpha=\varepsilon\beta$, the map
  \[\gamma:\mathcal D\longrightarrow\mathcal S,\quad d\longmapsto\bigl(\alpha(d),\beta(d)\bigr)\]
  is the unique ring homomorphism with $\pi_{\mathcal A}\gamma=\alpha$ and $\pi_{\mathcal B}\gamma=\beta$. This is the universal property of the pullback \cite[Chapter~III, Section~4]{maclane1998}.
 \end{remark}

 For the fiber product, entrywise pairing gives
 \begin{equation}\label{eq:matrixpair}
  \mathcal{S}^{\ell\times m}\cong \{(M_{\mathcal{A}},M_{\mathcal{B}})\in \mathcal{A}^{\ell\times m}\times \mathcal{B}^{\ell\times m}: \varphi(M_{\mathcal{A}})=\varepsilon(M_{\mathcal{B}})\}.
 \end{equation}
 The compatibility equality holds in $\mathcal{C}^{\ell\times m}$, and matrix operations are inherited from the direct product. For $n\geq2$, $1\leq i\neq j\leq n$, and $(a,b)\in\mathcal S$, under the identification \eqref{eq:matrixpair}, the elementary matrix $e_{ij}((a,b))\in E_n(\mathcal S)$ corresponds to
 \[\bigl(e_{ij}(a),e_{ij}(b)\bigr) \in E_n(\mathcal A)\times E_n(\mathcal B),\]
 whose components are compatible because $\varphi(e_{ij}(a)) =e_{ij}(\varphi(a)) =e_{ij}(\varepsilon(b)) =\varepsilon(e_{ij}(b))$. The inverse of $e_{ij}((a,b))$ is $e_{ij}((-a,-b))$. For $W\in\mathcal S^{n\times m}$ represented by $(W_{\mathcal A},W_{\mathcal B})$, left multiplication gives
 \[e_{ij}((a,b))W = \bigl(e_{ij}(a)W_{\mathcal A},\,e_{ij}(b)W_{\mathcal B}\bigr).\]

 \begin{lemma}[Quotient fiber products, {\cite[Example~4.1]{Aschenbrenner2020}}]\label{prelim:quotient}
  For ideals $I,J$ of a ring $\mathcal{B}$, let $\rho_I:\mathcal{B}/I\to \mathcal{B}/(I+J)$ and $\rho_J:\mathcal{B}/J\to \mathcal{B}/(I+J)$ be the canonical quotient maps. Then the map
  \[ \mathcal{B}/(I\cap J)\longrightarrow \mathcal{B}/I\times_{\mathcal{B}/(I+J)}\mathcal{B}/J, \qquad b+(I\cap J)\longmapsto(b+I,b+J), \]
  is an isomorphism.
 \end{lemma}

 If $I+J=\mathcal B$ in Lemma~\ref{prelim:quotient}, then the common quotient $\mathcal{B}/(I+J)$ is the zero ring. Thus, the compatibility condition is automatic and the fiber product is the direct product $\mathcal B/I\times\mathcal B/J$. More generally, for pairwise comaximal ideals $I_1,\ldots,I_t$ of $\mathcal{B}$, the Chinese remainder theorem gives
 \[\mathcal B/\bigcap_{j=1}^t I_j\cong\prod_{j=1}^t\mathcal B/I_j, \quad b+\bigcap_{j=1}^t I_j\longmapsto(b+I_j)_{j=1}^t.\]
 Furthermore, one can directly verify that $\bigcap_{j=1}^t I_j=\prod_{j=1}^t I_j$ under these pairwise comaximal conditions.

 The following lemma gives analogues of the assertions in Lemma~\ref{prelim:product} for fiber products.

 \begin{lemma}\label{prelim:fiber}
  Let $\mathcal{A},\mathcal{C},\mathcal{D}$ be rings. Assume that $\varphi:\mathcal{A}\twoheadrightarrow \mathcal{C}$ and $\varepsilon:\mathcal{D}\twoheadrightarrow \mathcal{C}$ are surjective ring homomorphisms, and set $\mathcal{S}=\mathcal{A}\times_{\mathcal{C}} \mathcal{D}$.
  \begin{enumerate}[label=\textup{(\roman*)}]
   \item A finite row over $\mathcal{S}$ is unimodular if and only if its two component rows are unimodular.

   \item If $\varepsilon$ has a ring section $\sigma$, then for every $n \geq 2$ the coordinate projections induce a group isomorphism
         \[ E_n(\mathcal{S})\cong \{(L_{\mathcal{A}},L_{\mathcal{D}})\in E_n(\mathcal{A})\times E_n(\mathcal{D}): \varphi(L_{\mathcal{A}})=\varepsilon(L_{\mathcal{D}})\}.\]
  \end{enumerate}
 \end{lemma}

 \begin{proof}
  (i) Necessity follows by applying the coordinate projections. For sufficiency, let $\vec{v} = (\tilde{v}_1,\ldots,\tilde{v}_m)$ be a row over $\mathcal{S}$, and write $\tilde{v}_i = (a_i,b_i)\in \mathcal{S}$ for $i=1,\ldots,m$. Suppose that the two component rows $(a_1,\ldots,a_m)$ and $(b_1,\ldots,b_m)$ associated with $\vec{v}$ are unimodular. Choose $f_i\in \mathcal{A}$ and $g_i\in \mathcal{D}$ such that
  \[ \sum_{i=1}^{m}f_i a_i = 1_{\mathcal{A}}, \quad \sum_{i=1}^{m}g_i b_i = 1_{\mathcal{D}}.\]
  Since $\varphi$ and $\varepsilon$ are surjective, the coordinate projections $\pi_{\mathcal{A}}: \mathcal{S} \rightarrow \mathcal{A}$ and $\pi_{\mathcal{D}}: \mathcal{S} \rightarrow \mathcal{D}$ are both surjective, as observed after Definition~\ref{def:fiber-product}. Thus for each $i=1,\ldots,m$, we may choose $\hat{f}_i, \hat{g}_i\in \mathcal{S}$ such that $\pi_{\mathcal{A}}(\hat{f}_i) = f_i$ and $\pi_{\mathcal{D}}(\hat{g}_i) = g_i$. Let $J = \langle \tilde{v}_1,\ldots,\tilde{v}_m \rangle_{\mathcal{S}}$, and set
  \[ u_{\mathcal{A}} =  \sum_{i=1}^{m} \hat{f}_i \tilde{v}_i, \quad u_{\mathcal{D}} =  \sum_{i=1}^{m} \hat{g}_i \tilde{v}_i.\]
  Then $u_{\mathcal{A}}, u_{\mathcal{D}}\in J$. Moreover, $\pi_{\mathcal{A}}(u_{\mathcal{A}}) = 1_{\mathcal{A}}$ and $\pi_{\mathcal{D}}(u_{\mathcal{D}}) = 1_{\mathcal{D}}$. Hence
  \[ 1_{\mathcal{S}} - u_{\mathcal{A}} = ( 0_{\mathcal{A}}, d') \text{ and } 1_{\mathcal{S}} - u_{\mathcal{D}} = (a', 0_{\mathcal{D}})\]
  for some $d'\in \ker(\varepsilon)$ and $a'\in \ker(\varphi)$, by the compatibility condition defining $\mathcal{S}$. Consequently, the following identities hold in $\mathcal{S}$:
  \[(1_{\mathcal{S}}-u_{\mathcal{A}})(1_{\mathcal{S}}-u_{\mathcal{D}})=0_{\mathcal{S}},\qquad 1_{\mathcal{S}}=u_{\mathcal{A}}+u_{\mathcal{D}}-u_{\mathcal{A}}u_{\mathcal{D}}\in J.\]
  It follows that $J = \mathcal{S}$.

  (ii) The coordinate projections send elementary matrices to elementary matrices. Their induced homomorphism is injective by \eqref{eq:matrixpair}. To prove surjectivity, take a compatible pair $(L_{\mathcal{A}},L_{\mathcal{D}})\in E_n(\mathcal{A}) \times E_n(\mathcal{D})$. It follows from  $L_{\mathcal{D}}\in E_n(\mathcal{D})$ that there are $e_{i_1j_1}(d_1),\ldots, e_{i_Nj_N}(d_N)$ $\in E_n(\mathcal{D})$ such that
  \[ L_{\mathcal{D}} = \prod_{t=1}^{N}e_{i_tj_t}(d_t),\]
  where $d_1,\ldots,d_N\in \mathcal{D}$. Since $\pi_{\mathcal{D}}$ is surjective, for each $t=1,\ldots,N$, there exists $a_t\in \mathcal{A}$ such that $(a_t,d_t)\in \mathcal{S}$ and $\pi_{\mathcal{D}}(a_t,d_t) = d_t$. Let
  \[ \tilde{L} = \prod_{t=1}^{N}e_{i_tj_t}((a_t,d_t)) = (Q, L_{\mathcal{D}}),\]
  where $Q = \prod_{t=1}^{N}e_{i_tj_t}(a_t)$. Then $Q \in  E_n(\mathcal{A})$ and $\tilde{L}\in E_n(\mathcal{S})$. Compatibility yields $\varphi(Q) = \varepsilon(L_{\mathcal{D}}) = \varphi(L_{\mathcal{A}})$. Thus $W = L_{\mathcal{A}} Q^{-1} \in E_n(\mathcal{A})$ satisfies $\varphi(W) = I_{n, \mathcal{C}}$. Since $\varepsilon \sigma \varphi (a) = \varphi (a)$ for every $a\in \mathcal{A}$, the ring section $\sigma$ defines the following ring homomorphism
  \[ \tau:\mathcal{A}\longrightarrow \mathcal{S},\qquad a\longmapsto(a,\sigma\varphi(a)). \]
  For each factor $e_{i_tj_t}(w_t)$ in an elementary factorization of $W$, we have
  \[ \tau(e_{i_tj_t}(w_t)) = e_{i_tj_t}(\tau(w_t)) = e_{i_tj_t}((w_t, \sigma\varphi(w_t))) \in E_n(\mathcal{S}).\]
  Applying $\tau$ to this factorization therefore gives $\tau(W)= (W, \sigma\varphi(W)) = (W,I_{n,\mathcal{D}})\in E_n(\mathcal{S})$. Then
  \[\tau(W)\widetilde L= (W,I_{n,\mathcal{D}}) (Q, L_{\mathcal{D}}) = (L_{\mathcal{A}},L_{\mathcal{D}}).\]
  This proves surjectivity of the homomorphism induced by the coordinate projections.
 \end{proof}

 \begin{remark}
  The isomorphisms in Lemmas \ref{prelim:product} (ii) and \ref{prelim:fiber} (ii) are both induced by the coordinate projections. For a direct product, the component matrices may be chosen independently; for the fiber product, they must satisfy $\varphi(L_{\mathcal A})=\varepsilon(L_{\mathcal D})$. The ring section of $\varepsilon$ ensures that every compatible pair in $E_n(\mathcal A)\times E_n(\mathcal D)$ lifts to an element of $E_n(\mathcal S)$.
 \end{remark}

 The componentwise descriptions in Lemmas~\ref{prelim:product} and \ref{prelim:fiber} will be used in Section~\ref{sec:row-selection} to establish the elementary row-selection property for direct products and fiber products.

\section{Proof of the main theorem}\label{sec:main}

 In this section, we prove Theorem~\ref{thm:main}. Section~\ref{sec:row-selection} introduces the elementary row-selection property and establishes it for Euclidean domains, direct products and fiber products. Section~\ref{sec:proof} uses this property to prove Smith equivalence for nonsingular square matrices and then completes the general proof.

\subsection{Elementary row selection over fiber products}\label{sec:row-selection}

 The following definition formalizes the row-reduction step used in our proof of Theorem~\ref{thm:main}.

 \begin{definition}\label{def:E}
  A ring $\mathcal{B}$ is said to have the \emph{elementary row-selection property}, abbreviated as $\EE$, if for every $n\geq2$ and every $M\in \mathcal{B}^{n\times n}$ whose entries generate the unit ideal (i.e., $I_1(M)=\mathcal{B}$), there exists $L\in E_n(\mathcal{B})$ such that the first row of $LM$ is unimodular.
 \end{definition}

 We first establish this property for Euclidean domains and finite direct products, using the componentwise description in Lemma~\ref{prelim:product}.

 \begin{lemma}\label{lem:ED}
  Every Euclidean domain has property $\EE$, and the class of rings with property $\EE$ is closed under finite direct products.
 \end{lemma}

 \begin{proof}
  Let $\mathcal{D}$ be a Euclidean domain and $n\geq2$. Let $M\in \mathcal{D}^{n\times n}$ satisfy $I_1(M)=\mathcal{D}$. It follows from $I_1(M)=\mathcal{D}$ that $d_1(M) = 1$. By the Smith normal form theorem over $\mathcal{D}$, there exist $U_0,V_0\in\GL_n(\mathcal{D})$ such that
  \[ S_M = U_0MV_0= \diag(1, \delta_2(M),\ldots,\delta_r(M),0,\ldots,0), \]
  where $r$ is the rank of $M$. Put $u=\det (U_0)\in \mathcal{D}^\times$ and set
  \[ U=\diag(u^{-1},1,\ldots,1)U_0,\qquad V=V_0\diag(u,1,\ldots,1). \]
  Then $UMV=S_M$ and $\det(U)=1$. By Lemma~\ref{lem:SL}, we have $U\in E_n(\mathcal{D})$.  Since $UM = S_M V^{-1}$, the first row of $UM$ is the first row of $V^{-1}$ and is therefore unimodular. Thus $\mathcal{D}$ has property $\EE$.

  For the second assertion, let $\mathcal{G}=\prod_{t=1}^s\mathcal{G}_t$, where each ring $\mathcal{G}_t$ has property $\EE$. Let $M=(M_1,\ldots,M_s) \in \mathcal{G}^{n\times n}$ satisfy $I_1(M)=\mathcal{G}$, where $M_t\in \mathcal{G}_t^{n\times n}$ for $1\leq t \leq s$. Applying the coordinate projections gives $I_1(M_t) = \mathcal{G}_t$ for each $t$. Choose $L_t\in E_n(\mathcal{G}_t)$ such that the first row of $L_tM_t$ is unimodular over $\mathcal{G}_t$. Lemma~\ref{prelim:product} gives $L=(L_1,\ldots,L_s)\in E_n(\mathcal{G})$ and shows that the first row of $LM$ is unimodular over $\mathcal{G}$. Hence $\mathcal{G}$ has property $\EE$.
 \end{proof}

 For a fiber product, the elementary matrices on the two components must have the same image in the common quotient ring. The following lemma allows us to select a unimodular row on one component while keeping this image fixed.

 \begin{lemma}\label{lem:relative}
  Let $\mathcal{D}$ be a Euclidean domain and let $\kappa$ be a field. Suppose $\varepsilon: \mathcal{D} \twoheadrightarrow \kappa$ is a surjective ring homomorphism that admits a ring section $\sigma$. Let $M\in \mathcal{D}^{n\times n}$ satisfy $I_1(M)=\mathcal{D}$, where $n \geq 2$. If the first row of $\varepsilon(M)$ is not the zero row, then there exists $L\in E_n(\mathcal{D})$ such that $\varepsilon(L)=I_{n,\kappa}$ and the first row of $LM$ is unimodular over $\mathcal{D}$.
 \end{lemma}

 \begin{proof}
  According to the Smith normal form theorem over $\mathcal{D}$ and the determinant normalization in the proof of Lemma~\ref{lem:ED}, there exist $U\in E_n(\mathcal{D})$ and $V\in\mathrm{GL}_n(\mathcal{D})$ such that
  \[S_M = UMV = \diag(1, \delta_2(M),\ldots,\delta_r(M),0,\ldots,0),\]
  where $r$ is the rank of $M$. Since $U\in E_n(\mathcal{D})$, there exist $e_{i_1j_1}(d_1),\ldots,e_{i_sj_s}(d_s)$ such that
  \begin{equation}\label{lem:relative-eq-1}
   U = \prod_{t=1}^{s}e_{i_tj_t}(d_t), \quad d_t\in \mathcal{D}.
  \end{equation}
  Let $U_{\varepsilon} = \varepsilon(U)$ and $U_{\sigma\varepsilon}= \sigma(U_{\varepsilon})$. It follows from \eqref{lem:relative-eq-1} that $U_{\varepsilon}\in E_n(\kappa)$ and $U_{\sigma\varepsilon}\in E_n(\mathcal{D})$. Moreover, the ring section identity $\varepsilon\sigma=\id_\kappa$ gives $\varepsilon(U_{\sigma\varepsilon})=U_\varepsilon$. Let $\vec e=(1,0,\ldots,0)$ denote the first standard row of length $n$. Set
  \[\vec a=(a_1,\ldots,a_n) =\vec e\,U_{\sigma\varepsilon}^{-1}=\vec e\,\sigma(U_\varepsilon^{-1})\in\mathcal{D}^{1\times n}.\]
  Since each entry of $\vec a$ lies in the subfield $\sigma(\kappa)\subseteq\mathcal{D}$, every nonzero entry is a unit of $\mathcal{D}$. Applying $\varepsilon$ to $\vec a \, S_M$ gives
  \begin{equation}\label{eq:relative-nonzero}
   \varepsilon (\vec a \, S_M) = (\varepsilon(a_1), \varepsilon(a_2 \, \delta_2(M)), \ldots, \varepsilon(a_r\, \delta_r(M)),0,\ldots,0) = \vec{e} \, \varepsilon(M)\, \varepsilon (V).
  \end{equation}
  Since the first row of $\varepsilon(M)$ is not the zero row (i.e., $\vec{e} \, \varepsilon(M) \neq \vec{0}$) and $\varepsilon (V)\in \mathrm{GL}_n(\kappa)$, we have $\vec{e} \, \varepsilon(M)\, \varepsilon (V) \neq \vec{0}$. It follows from \eqref{eq:relative-nonzero} that
  \[\varepsilon(a_1) \neq 0, \text{ or } \varepsilon(a_{j} \, \delta_{j}(M)) \neq 0 \text{ for some integer } 2 \leq j \leq r.\]

  If $\varepsilon(a_1) \neq 0$, then $a_1 \in \mathcal{D}^\times$. Let $L = U_{\sigma\varepsilon}^{-1}\, U$. Then $\varepsilon(L) = I_{n,\kappa}$. Since
  \[ \vec{e} \, LM = \vec{e} \, U_{\sigma\varepsilon}^{-1}\, U \, M = \vec{a} \, S_M\, V^{-1} = (a_1, a_2\, \delta_2(M),\ldots, a_r\, \delta_r(M), 0,\ldots,0) \, V^{-1},\]
  and right multiplication by $V^{-1}$ preserves the ideal generated by the row entries, $\vec{e} \, LM $ is unimodular over $\mathcal{D}$.

  If $\varepsilon(a_1) = 0$, then $\varepsilon(a_{j} \, \delta_{j}(M)) \neq 0$ for some integer $2 \leq j \leq r$. Since $a_1\in \sigma(\kappa)$, we have $a_1 = \sigma(\varepsilon(a_1))=0$. Moreover, $a_j \in \mathcal{D}^\times$ and $\varepsilon(a_{j} \, \delta_{j}(M))\in \kappa^{\times}$. Set
  \[ b=a_j\, \delta_j(M), \quad c=\sigma\bigl(\varepsilon(b)^{-1}\bigr), \quad q=1_{\mathcal{D}}-cb, \quad E=e_{j1}(qa_j^{-1})\in E_n(\mathcal{D}). \]
  Since $\varepsilon(c)\,\varepsilon(b)=1_\kappa$, we have $q\in\ker\varepsilon$ and $\varepsilon(E)=I_{n,\kappa}$. Moreover,
  \[\vec a \, E\, S_M=(q,a_2\delta_2(M),\ldots,a_j\delta_j(M),\ldots,a_r\delta_r(M),0,\ldots,0) \in\mathcal{D}^{1\times n}.\]
  Its first and $j$th entries generate the unit ideal of $\mathcal{D}$ because $q+cb=1_{\mathcal{D}}$. Thus $\vec a E S_M$ is unimodular over $\mathcal{D}$. Let $L=U_{\sigma\varepsilon}^{-1}EU\in E_n(\mathcal{D})$. Then
  \[ \varepsilon(L)=U_\varepsilon^{-1}I_{n,\kappa}U_\varepsilon=I_{n,\kappa}. \]
  The first row of $LM$ is
  \[ \vec e\,LM=\vec a ES_M V^{-1}\in\mathcal{D}^{1\times n}, \]
  and is unimodular over $\mathcal{D}$.
 \end{proof}

 The ring section transports a selected operation on one component to a compatible operation on the other. Lemma~\ref{lem:relative} then allows the second operation to be adjusted without changing its image in the common quotient.

 \begin{proposition}\label{prop:fiber-ers}
  Let $\mathcal{A}$ be a ring with property $\EE$, and let $\mathcal{D}$ be a Euclidean domain and $\kappa$ a field. Suppose $\varphi:\mathcal{A}\twoheadrightarrow\kappa$ and $\varepsilon:\mathcal{D}\twoheadrightarrow\kappa$ are surjective ring homomorphisms. If $\varepsilon$ admits a ring section $\sigma$, then $\mathcal{S}=\mathcal{A} \times_\kappa\mathcal{D}$ has property $\EE$.
 \end{proposition}

 \begin{proof}
  Let $M=(M_{\mathcal{A}},M_{\mathcal{D}})\in\mathcal{S}^{n\times n}$ satisfy $I_1(M)=\mathcal{S}$, where $n\geq 2$. Then $\varphi(M_{\mathcal{A}})= \varepsilon(M_{\mathcal{D}})$, and applying the coordinate projections gives $I_1(M_{\mathcal{A}})=\mathcal{A}$ and $I_1(M_{\mathcal{D}})=\mathcal{D}$. Since $\mathcal{A}$ has property $\EE$, there exists $L_{\mathcal{A}}\in E_n(\mathcal{A})$ such that the first row of $L_{\mathcal{A}}M_{\mathcal{A}}$ is unimodular over $\mathcal{A}$. Let $P=\sigma\varphi(L_{\mathcal{A}})$. Applying $\sigma\varphi$ to an elementary factorization of $L_{\mathcal{A}}$ gives $P\in E_n(\mathcal{D})$. Set $M_{\mathcal{D}}' = PM_{\mathcal{D}}$. Since $P$ is invertible, we have $I_1(M_{\mathcal{D}}')=\mathcal{D}$. Compatibility and $\varepsilon\sigma=\operatorname{id}_\kappa$ give
  \begin{equation}\label{prop:fiber-ers-eq}
   \varepsilon(M_{\mathcal{D}}')
    =\varepsilon(P)\,\varepsilon(M_{\mathcal{D}})
    =\varphi(L_{\mathcal{A}})\,\varphi(M_{\mathcal{A}})
    =\varphi(L_{\mathcal{A}}M_{\mathcal{A}}).
  \end{equation}
  Let $\vec e=(1,0,\ldots,0)$ denote the first standard row of length $n$. Since $\vec e \, L_{\mathcal{A}}M_{\mathcal{A}}$ is unimodular over $\mathcal{A}$, we have $\vec e \, \varphi(L_{\mathcal{A}}M_{\mathcal{A}}) \neq \vec{0}$. It follows from \eqref{prop:fiber-ers-eq} that $\vec{e} \, \varepsilon(M_{\mathcal{D}}')$ is not the zero row. By Lemma~\ref{lem:relative}, there exists $L_{\mathcal{D}}\in E_n(\mathcal{D})$ such that $\varepsilon(L_{\mathcal{D}})=I_{n,\kappa}$ and $\vec{e} \, L_{\mathcal{D}}M_{\mathcal{D}}'$ is unimodular over $\mathcal{D}$. Since
  \[ \varepsilon(L_{\mathcal{D}}P)=\varphi(L_{\mathcal{A}}), \]
  Lemma~\ref{prelim:fiber} (ii) gives $L=(L_{\mathcal{A}},L_{\mathcal{D}}P)\in E_n(\mathcal{S})$. Under the coordinate projections, the first row of $LM$ maps to the first rows of $L_{\mathcal{A}}M_{\mathcal{A}}$ and $L_{\mathcal{D}}M_{\mathcal{D}}'$, respectively. Both are unimodular, so Lemma~\ref{prelim:fiber} (i) shows that the first row of $LM$ is unimodular over $\mathcal{S}$.
 \end{proof}

\subsection{From row selection to Smith equivalence}\label{sec:proof}

 We now apply the results of Section~\ref{sec:row-selection} to the problem of Smith equivalence. We first treat nonsingular square matrices and then extend the result to the general setting of Theorem~\ref{thm:main}.

 \begin{proposition}\label{prop:reduction}
  Let $d\in \mathcal{R} \setminus k$ be squarefree, and suppose $\mathcal{R}/\ideal{d}$ has property $\EE$. Let $F\in \mathcal{R}^{\ell\times \ell}$ be of full rank such that the squarefree part of $\det(F)$ divides $d$. Then
  \begin{equation*}
   F\sim S_F\quad\Longleftrightarrow\quad J_i(F)=\mathcal{R}\quad(1\leq i\leq \ell).
  \end{equation*}
 \end{proposition}

 \begin{proof}
  It suffices to prove sufficiency. The case $\ell=1$ is immediate, so assume $\ell\geq2$. Set $\overline{\mathcal R}=\mathcal R/\ideal d$ and let $\rho:\mathcal R\twoheadrightarrow\overline{\mathcal R}$ be the canonical quotient map. Let $M\in\mathcal R^{\ell \times \ell}$ be such that $I_1(M)=\mathcal R$ and $\det(M) \neq 0$, with every irreducible factor of $\det (M)$ dividing $d$. Then $I_1(\rho(M))=\overline{\mathcal R}$. Since $\overline{\mathcal R}$ has property $\EE$, there exists $L_{\overline{\mathcal R}}\in E_\ell(\overline{\mathcal R})$ such that the first row of $L_{\overline{\mathcal R}}\rho(M)$ is unimodular over $\overline{\mathcal R}$. Since $L_{\overline{\mathcal R}}\in E_\ell(\overline{\mathcal R})$, there exist $e_{i_1j_1}(\overline{d}_1),\ldots,e_{i_sj_s}(\overline{d}_s)$ such that
  \[ L_{\overline{\mathcal R}} = \prod_{t=1}^{s} e_{i_tj_t}(\overline{d}_t), \quad \overline{d}_t \in \overline{\mathcal R}.\]
  As $\rho$ is surjective, there exists $d_t\in \mathcal R$ such that $\rho(d_t) = \overline{d}_t$ for all $1\leq t \leq s$. Let $L = \prod_{t=1}^{s} e_{i_tj_t}(d_t)$. Then $\rho(L) = L_{\overline{\mathcal R}}$ and $L\in E_\ell(\mathcal R)$. Let $I \subseteq \mathcal R$ be the ideal generated by the first row of $LM$. Since $\rho(LM) = L_{\overline{\mathcal R}} \, \rho(M)$ and  the first row of $L_{\overline{\mathcal R}}\rho(M)$ is unimodular over $\overline{\mathcal R}$, we have
  \begin{equation}\label{eq:unitmod}
   I+\ideal d=\mathcal R,\quad \det (M)=\det(LM)\in I.
  \end{equation}
  Since every irreducible factor of $\det (M)$ divides $d$, there exists some integer $N\geq 1$ such that $\det(M)\mid d^N$. Then $d^N\in I$. Choose $a\in I$ and $b\in\mathcal R$ with $a+bd=1$. Then
  \[ 1=a\sum_{j=0}^{N-1}(bd)^j+b^Nd^N\in I. \]
  It follows that the first row of $LM$ is unimodular over $\mathcal R$.

  Now assume that $F\in\mathcal R^{\ell\times \ell}$ satisfies $J_i(F)=\mathcal R$ for $1\le i\le \ell$. We proceed by induction on $\ell$. Let $F=d_1(F) \cdot F_0$. Then for each $1\leq i \leq \ell$ we have
  \[
    I_i(F)=d_1(F)^i \,I_i(F_0),\quad
    d_i(F)=d_1(F)^i\, d_i(F_0),\quad
    J_i(F_0)=J_i(F)=\mathcal R.
  \]
  In particular, $I_1(F_0)=\mathcal R$, and every irreducible factor of $\det (F_0)$ divides $d$. By the first part of the proof, there exists $L_0\in E_\ell(\mathcal R)$ such that the first row of $L_0F_0$ is unimodular over $\mathcal R$. By Theorem~\ref{thm:QS}, there exists $V\in\GL_\ell(\mathcal R)$ such that
  \[ L_0F_0V=\begin{pmatrix}1&0_{1\times (\ell-1)} \\ \vec c&F_1\end{pmatrix}, \]
  where $\vec c\in\mathcal R^{(\ell-1)\times1}$ and $F_1\in\mathcal R^{(\ell-1)\times(\ell-1)}$.
  Moreover,
  \[ \begin{pmatrix}1&0_{1\times (\ell-1)} \\-\vec c&I_{\ell-1}\end{pmatrix}L_0F_0V  =\diag(1,F_1). \]
  It follows that $F_0\sim \diag(1,F_1)$. Consequently, for $1\le i\le \ell-1$, a direct computation of the $(i+1)\times (i+1)$ minors of this block diagonal matrix yields
  \begin{equation}\label{eq:minorblock}
   I_{i+1}(F_0)=I_i(F_1)+I_{i+1}(F_1)=I_i(F_1).
  \end{equation}
  Here, the last equality follows from the inclusion $I_{i+1}(F_1) \subseteq I_i(F_1)$ given by Laplace expansion. Taking determinantal divisors in \eqref{eq:minorblock} gives $d_{i+1}(F_0)=d_i(F_1)$. Furthermore, $J_{i+1}(F_0)=J_i(F_1)=\mathcal R$. Since $\det (F_1) \doteq \det (F_0)$, all its irreducible factors still divide $d$, so the induction hypothesis applies. Suppose the Smith normal form of $F_1$ is $\diag(h_1,\cdots,h_{\ell-1})$, where $h_1,\ldots,h_{\ell-1}\in \mathcal R \setminus \{0\}$ satisfy $h_1\mid \cdots \mid h_{\ell-1}$. Then
  \[ F\sim\diag(d_1(F),d_1(F) \, h_1 ,\ldots,d_1(F) \, h_{\ell-1}). \]
  Clearly, these monic entries form a divisibility chain, and their successive products are exactly the determinantal divisors of $F$. Therefore, this diagonal matrix is precisely the Smith normal form $S_F$.
 \end{proof}

 To apply Proposition~\ref{prop:reduction}, it remains to establish $\EE$ for the squarefree quotient associated with an admissible list. Lemma~\ref{lem:ED} and Proposition~\ref{prop:fiber-ers} provide the successive direct product and fiber product steps.

 \begin{proof}[Proof of Theorem~\ref{thm:main}]
  It remains to prove sufficiency. Transposing $F$ if necessary, we may assume that $\ell\leq m$. Suppose that $J_i(F)=\mathcal{R}$ for $1\leq i\leq r$. According to Lemma~\ref{lem:rectangular}, there exists a nonsingular square matrix $G\in \mathcal{R}^{r\times r}$ such that
  \[d_i(G)=d_i(F) \text{ and } J_i(G)=J_i(F)=\mathcal{R}, \text{ where } i=1,\ldots,r.\]
  Let $(p_1,\ldots,p_s)$ be an admissible ordering of the distinct monic irreducible factors of $d_r(F)$, equivalently of $\det(G)$. If $s=0$, then $\det(G) \doteq 1$, so $G$ is unimodular. Thus $F\sim S_F$, whose nonzero block is $I_r$. Now suppose that $s\geq 1$. Let $q_j=p_1\cdots p_j$ for $1\leq j \leq s$, and set $d=q_s$. We show by induction on $j$ that $\mathcal{R}/\ideal{q_j}$ has property $\EE$.

  For $j=1$, $\mathcal{R}/\ideal{q_1}=\mathcal{R}/\ideal{p_1}$ is Euclidean by Definition~\ref{def:admissible} (i), and has property $\EE$ by Lemma~\ref{lem:ED}. For the inductive step, take $j\in \{2,\ldots,s\}$ and assume that $\mathcal{R}/\ideal{q_{j-1}}$ has property $\EE$. Since $\mathcal R$ is a UFD and $\gcd(q_{j-1},p_j)=1$, we have $\ideal{q_{j-1}}\cap\ideal{p_j}=\ideal{q_j}$. Therefore, Lemma~\ref{prelim:quotient} gives
  \begin{equation}\label{eq:fiberiso}
   \mathcal{R}/\ideal{q_j}\simeq \mathcal{R}/\ideal{q_{j-1}}\times_{\mathcal{C}_j}\mathcal{R}/\ideal{p_j},
  \end{equation}
  where $\mathcal{C}_j=\mathcal{R}/\ideal{q_{j-1},p_j}$. The cumulative intersection at this step is represented by the following pullback square
  \[ \begin{tikzcd}[row sep=large,column sep=large]
     \mathcal{R}/\ideal{q_j} \arrow[r,two heads] \arrow[d,two heads]
     & \mathcal{R}/\ideal{q_{j-1}} \arrow[d,two heads,"\varphi_j"] \\
     \mathcal{D}_j=\mathcal{R}/\ideal{p_j} \arrow[r,two heads,"\varepsilon_j"']
     & \mathcal{C}_j=\mathcal{R}/\ideal{q_{j-1},p_j},
     \end{tikzcd} \]
  where all four maps in the above diagram are canonical quotient maps. If $\mathcal C_j=0$, the fiber product in \eqref{eq:fiberiso} is a direct product, so $\mathcal{R}/\ideal{q_j}$ has property $\EE$ by Lemma~\ref{lem:ED}. If $\mathcal C_j$ is a field, then admissibility ensures that $\mathcal D_j$ is Euclidean and $\varepsilon_j$ has a ring section. Hence, $\mathcal{R}/\ideal{q_j}$ has property $\EE$ by Proposition~\ref{prop:fiber-ers}. It follows by induction that $\mathcal R/\ideal d$ has property $\EE$.

  Since all irreducible factors of $\det (G)$ divide $d$, Proposition~\ref{prop:reduction} implies that $G\sim S_G$. Extending the matrices implementing this equivalence by identity blocks and reinserting the zero rows and columns yields $F\sim S_F$.
 \end{proof}

\section{Families of highest determinantal divisors with admissible support}\label{sec:structures}

 This section illustrates the scope of Theorem~\ref{thm:main}. We first show that the highest determinantal divisors considered by Lu and Tan \cite{LuTan2026} have admissible support and then construct two further families with this property.

\subsection{\texorpdfstring{The class $f(x)(p(x)y-q(x))^N$}{The class f(x) times (p(x)y-q(x)) to the power N}}\label{sec:linear}

 Let $F\in\mathcal{R}^{\ell\times m}$ have positive rank $r$. Using methods from symbolic computation, Lu and Tan \cite{LuTan2026} proved that Frost and Storey's assertion holds whenever $d_r(F)\doteq f(x)(p(x)y-q(x))^N$, where $f,p,q\in k[x]$, $\gcd(p,q)=1$, and $N$ is a nonnegative integer. To the best of our knowledge, this class includes, up to polynomial changes of coordinates, all forms of $d_r(F)$ previously shown to guarantee Frost and Storey's assertion in two variables (see, e.g., \cite{LuLAA2026,Zeng2026Poly,ZhengXP2023New}). We give an alternative proof of Lu and Tan's result by verifying that $d_r(F)$ has admissible support and applying Theorem~\ref{thm:main}.

 \begin{proposition}\label{App-FormOne-Prop-1}
  Let $h\in k[x]$ be a nonzero polynomial. Put
  \[ k[x]_h =\left\{ \frac{f}{h^j} : f\in k[x],~ j \in \mathbb{Z}_{\geq 0} \right\},\]
  where $k[x]_h$ denotes the localization of $k[x]$ at the multiplicative set $\{1,h,h^2,\ldots\}$. Then $k[x]_h$ is a Euclidean domain.
 \end{proposition}

 \begin{proof}
  Since $k[x]_h \subset k(x)$, it is an integral domain. For any nonzero element $b = f/h^j \in k[x]_h$, if $f\in k^{\times}$, then $b$ is a unit in $k[x]_h$. If $f\in k[x] \setminus k$, then unique factorization in $k[x]$ gives
  \[ f = c \prod_{i=1}^{s}p_i^{e_i}, \quad c\in k^{\times}, ~ e_i \in \mathbb{Z}_{\geq 1},\]
  where $s\geq 1$, and $p_1,\ldots,p_s$ are distinct monic irreducible polynomials. Set
  \[ g=c\prod_{\substack{1\le i\le s\\ p_i\mid h}} p_i^{e_i}, \qquad b_0=\prod_{\substack{1\le i\le s\\ p_i\nmid h}} p_i^{e_i}, \]
  with empty products equal to $1$. Thus $f = gb_0$, with $b_0$ monic and $\gcd(b_0, h)=1$. Let $e = \max_{1\leq i \leq s}\{e_i\}$. Then $g\mid h^e$. It follows that
  \[ g^{-1} = \frac{h^e/g}{h^e} \in k[x]_h.\]
  Therefore, $b = ub_0$, where $u = g/h^j \in k[x]_h$ is a unit. Suppose also that $b = u'b_0'$, where $u'\in k[x]_h$ is a unit, $b_0'\in k[x]$ is monic and $\gcd(b_0',h)=1$. Since $b_0/b_0' = u'/u \in k[x]_h$, there exist $q\in k[x]$ and $j_0 \in \mathbb{Z}_{\geq 0}$ such that $b_0/b_0' = q/h^{j_0}$. Then $b_0h^{j_0} = b_0'q$. It follows from $\gcd(b_0',h)=1$ that $b_0'\mid b_0$. Similarly, $b_0\mid b_0'$. Monicity gives $b_0 = b_0'$, and hence $u = u'$. As a consequence, every nonzero element $b\in k[x]_h$ has a unique representation $b = ub_0$, where $u\in k[x]_h$ is a unit and $b_0\in k[x]$ is monic with $\gcd(b_0,h)=1$.

  Define the following function
  \[ \deg_h:k[x]_h\setminus\{0\}\longrightarrow\mathbb{Z}_{\ge0}, \qquad \deg_h(b)=\deg (b_0). \]
  The uniqueness of $b_0$ shows that this function is well defined. It is straightforward to verify that $\deg_h(b) = 0$ if and only if $b$ is a unit in $k[x]_h$. For any nonzero polynomial $f\in k[x]$, write $f = gb_0$ as above. Since $g\in k[x] \setminus \{0\}$, we have $\deg_h(f) = \deg(b_0) \leq \deg(f)$.

  Let $a = f/h^j \in k[x]_h$ and $b = ub_0\in k[x]_h \setminus \{0\}$. If $b$ is a unit, then take quotient $ab^{-1}$ and remainder zero. Otherwise, $\deg(b_0) > 0$. Since $\gcd(h^j,b_0) = 1$, there exist $u_0,v_0\in k[x]$ such that
  \begin{equation}\label{Prop-local-eq1}
   u_0h^j + v_0b_0 = 1.
  \end{equation}
  By Euclidean division in $k[x]$, there exist $q_0, r_0\in k[x]$ such that
  \begin{equation}\label{Prop-local-eq2}
   fu_0 = q_0b_0 + r_0, \quad \text{where } r_0 = 0 \text{ or } \deg(r_0) < \deg(b_0).
  \end{equation}
  Combining \eqref{Prop-local-eq1} and \eqref{Prop-local-eq2}, we have
  \begin{equation}\label{Prop-local-eq3}
   f - h^j r_0 = f(u_0h^j + v_0b_0) - h^j(fu_0 - q_0b_0) = (fv_0+h^jq_0)b_0.
  \end{equation}
  Dividing \eqref{Prop-local-eq3} by $h^j$ in $k[x]_h$ yields
  \[ a = qb+r_0, \quad q = u^{-1} \frac{fv_0+h^jq_0}{h^j}\in k[x]_h.\]
  If $r_0 \neq 0$, then
  \[ \deg_h(r_0) \leq \deg(r_0) < \deg(b_0) = \deg_h(b).\]
  This proves the Euclidean division property of $k[x]_h$.
 \end{proof}

 \begin{lemma}\label{App-FormOne-Lem-1}
  Let $p,q\in k[x]$ satisfy $p \neq 0$ and $\gcd(p,q)=1$. Set $g = p(x)y-q(x)$ and $\mathcal{D} = \mathcal{R}/ \langle g \rangle$. Denote by $\bar x,\bar y$ the classes of $x,y$ in $\mathcal{D}$. Then the assignment
  \begin{equation}\label{eq:primitive-localization}
   \Phi_p:\mathcal{D}\longrightarrow k[x]_p,
   \qquad f(\bar x, \bar y) \longmapsto f\left(x, \frac{q(x)}{p(x)}\right), \quad (f\in \mathcal{R})
  \end{equation}
  defines an isomorphism. In particular, $\mathcal{D}$ is a Euclidean domain.
 \end{lemma}

 \begin{proof}
  If there exist $f_1,f_2\in \mathcal{R}$ such that $f_1(\bar x, \bar y) = f_2(\bar x, \bar y)$, then $f_1 - f_2 = gh$ for some $h\in \mathcal{R}$. Since
  \[ g\left(x, \frac{q(x)}{p(x)}\right) = p(x) \frac{q(x)}{p(x)} - q(x) = 0,\]
  the two polynomials have the same image under the stated substitution. Thus $\Phi_p$ is well defined. Substitution preserves addition, multiplication, and the identity, so $\Phi_p$ is a homomorphism. Since $\gcd(p,q) = 1$, there exist $a,b\in k[x]$ such that $ap+bq=1$. Let $u = a + by$. Then $\bar u = a(\bar x) + b(\bar x) \bar y \in \mathcal{D}$. Since $p(\bar x) \bar y = q(\bar x)$ in $\mathcal{D}$, we have
  \[ p(\bar x) \bar u = p(\bar x) a(\bar x) + p(\bar x) b(\bar x)\bar y = 1_{\mathcal{D}}.\]
  It follows that $\bar u$ is the inverse of $p(\bar x)$ in $\mathcal{D}$. Define the following map
  \[ \Psi_p: k[x]_p \longrightarrow \mathcal{D},
     \qquad \frac{r(x)}{p(x)^j} \longmapsto r(\bar x)\, \bar u^j, \quad (r\in k[x], ~ j \in \mathbb{Z}_{\ge0}).\]
  First, we check that $\Psi_p$ is well defined. Suppose that $r_1(x)/p(x)^{j_1} = r_2(x)/p(x)^{j_2}$. Then $r_1(x)p(x)^{j_2} = r_2(x)p(x)^{j_1}$. Substituting $\bar x$ and multiplying by $\bar u^{j_1+j_2}$ gives $r_1(\bar x) \, \bar u^{j_1} = r_2(\bar x) \, \bar u^{j_2}$. Second, we verify that $\Psi_p$ is a homomorphism. For $r_3(x),r_4(x)\in k[x]$ and $j_3,j_4\in \mathbb{Z}_{\ge0}$, we have
  \[ \begin{aligned}
     \Psi_p\left(\frac{r_3(x)}{p(x)^{j_3}}+\frac{r_4(x)}{p(x)^{j_4}}\right) &= \Psi_p\left(\frac{r_3(x)p(x)^{j_4}+r_4(x)p(x)^{j_3}}{p(x)^{j_3+j_4}}\right)\\
     &=\bigl(r_3(\bar x)p(\bar x)^{j_4}+r_4(\bar x)p(\bar x)^{j_3}\bigr) \, \bar u^{j_3+j_4}\\
     &=r_3(\bar x) \, \bar u^{j_3}+ r_4(\bar x) \, \bar u^{j_4},\\
     \Psi_p\left(\frac{r_3(x)}{p(x)^{j_3}}\,\frac{r_4(x)}{p(x)^{j_4}}\right) &=  \Psi_p\left(\frac{r_3(x)\, r_4(x)}{p(x)^{j_3+j_4}}\right)\\
     &=r_3(\bar x)r_4(\bar x) \, \bar u^{j_3+j_4}\\
     &=\bigl(r_3(\bar x)\, \bar u^{j_3}\bigr)\, \bigl(r_4(\bar x)\, \bar u^{j_4}\bigr).
     \end{aligned} \]
  Moreover, $\Psi_p(c) = c \cdot 1_{\mathcal{D}}$ for $c\in k$. Third, we show that $\Psi_p$ is the inverse of $\Phi_p$. In $k[x]_p$, we have
  \[\Phi_p(\bar u) = a(x) + b(x) \frac{q(x)}{p(x)} = p(x)^{-1}.\]
  Then for every $r(x)/p(x)^j\in k[x]_p$, we obtain
  \[(\Phi_p\, \Psi_p) \left( \frac{r(x)}{p(x)^j}\right) = \Phi_p (r(\bar x)\, \bar u^j) = r(x)\, (\Phi_p (\bar u))^j = \frac{r(x)}{p(x)^j}.\]
  Conversely, $q(\bar x)\, \bar u = p(\bar x) \, \bar y \, \bar u = \bar y$ in $\mathcal{D}$. Since $\Psi_p(x) = \bar x$ and $\Psi_p$ preserves constants, for every $f\in \mathcal{R}$ we have
  \[(\Psi_p\, \Phi_p) (f(\bar x, \bar y)) = \Psi_p \left(f\left(x,\frac{q(x)}{p(x)}\right)\right) = f(\bar x, q(\bar x)\, \bar u) = f(\bar x, \bar y).\]
  Thus $\Phi_p$ and $\Psi_p$ are inverse isomorphisms. It follows from Proposition~\ref{App-FormOne-Prop-1} that $\mathcal{D}$ is a Euclidean domain.
 \end{proof}

 \begin{corollary}\label{App-FormOne-Coro-1}
  Let $F\in \mathcal{R}^{\ell \times m}$ have rank $r$, where $1\leq r \leq \min\{\ell,m\}$. Suppose that $d_r(F) \doteq f(x)(p(x)y-q(x))^N$, where $f,p,q\in k[x]$, $\gcd(p,q)=1$, and $N$ is a nonnegative integer. Then $F\sim S_F$ if and only if $J_i(F) = \mathcal{R}$ for $i=1,\ldots,r$.
 \end{corollary}

 \begin{proof}
  By Theorem~\ref{thm:main}, it suffices to give an admissible ordering of the distinct irreducible factors of $d_r(F)$.

  Since $F$ has positive rank $r$, $d_r(F)\neq 0$, and hence $f \neq 0$. Suppose that $N=0$ or $p=0$. If $N=0$, then $d_r(F) \doteq f$. If $p=0$, the condition $\gcd(p,q)=1$ implies that $q\in k^{\times}$, so $d_r(F) \doteq (-q)^Nf$. Thus, in either case, $d_r(F)$ is a nonzero polynomial in $k[x]$. If $d_r(F)\in k^{\times}$, then its support is empty and hence admissible. If $d_r(F)\in k[x] \setminus k$, then write
  \[d_r(F) = \prod_{i=1}^{t}h_i^{e_i},\quad e_i \in \mathbb{Z}_{\geq 1},\]
  where $t\geq 1$, and $h_1,\ldots,h_t\in k[x]$ are distinct monic irreducible polynomials. For each $i$, the quotient ring
  \[ \mathcal{R}/\langle h_i\rangle \cong \bigl(k[x]/\langle h_i\rangle\bigr)[y] \]
  is a Euclidean domain. Since the $h_i$ are pairwise coprime in $k[x]$, we have
  \[ \left\langle h_1\cdots h_{j-1},h_j\right\rangle_{\mathcal{R}} = \mathcal{R}, \qquad j=2,\ldots,t. \]
  Consequently, the corresponding quotient rings are zero rings, so conditions (ii) and (iii) of Definition~\ref{def:admissible} are satisfied. Hence $(h_1,\ldots,h_t)$ is an admissible ordering.

  We may now assume that $p\neq0$ and $N\geq1$. Let $g = p(x)y-q(x)$. Since $\gcd(p,q)=1$, $g$ is an irreducible polynomial in $\mathcal{R}$. Let $\mathcal{D} = \mathcal{R}/\langle g \rangle$. It follows from Lemma~\ref{App-FormOne-Lem-1} that $\mathcal{D}$ is a Euclidean domain. If $f\in k[x]$ is a nonzero constant, then the only irreducible factor of $d_r(F)$ is $g$ (up to multiplication by a unit in $k$). Thus the ordered list $(g)$ is admissible. If $f\in k[x] \setminus k$, then unique factorization in $k[x]$ gives
  \[ f = c \prod_{i=1}^{s}p_i^{e'_i}, \quad c\in k^{\times}, ~ e'_i \in \mathbb{Z}_{\geq 1},\]
  where $s\geq 1$, and $p_1,\ldots,p_s\in k[x]$ are distinct monic irreducible polynomials. For each $i$, set $\kappa_i = k[x] / \langle p_i \rangle$ and $\mathcal{D}_i = \mathcal{R}/ \langle p_i \rangle$. Then $\kappa_i$ is a field, and $\mathcal{D}_i \cong \kappa_i[y]$ is a Euclidean domain. Therefore, the ordered list
  \[(g, p_1,\ldots,p_s)\]
  satisfies condition (i) of Definition~\ref{def:admissible}. For $j \geq 2$ and $i<j$, a B\'{e}zout identity for $p_i$ and $p_j$ shows that the class of $p_i$ is a unit in $\mathcal{D}_j$. Hence
  \[\left\langle g \prod_{i=1}^{j-1} p_i, p_j \right\rangle_{\mathcal{R}} = \langle g, p_j \rangle_{\mathcal{R}} \text{ for } j=1,\ldots,s.\]
  Let $\mathcal{C}_j = \mathcal{R}/ \langle  g \prod_{i=1}^{j-1} p_i, p_j \rangle$, where $j=1,\ldots,s$. Then
  \[\mathcal{C}_j =  \mathcal{R}/\langle g, p_j \rangle \cong \kappa_j[y]/\langle \bar p_{\kappa_j} y - \bar q_{\kappa_j} \rangle,\]
  where $\bar p_{\kappa_j}, \bar q_{\kappa_j}$ are the images of $p,q$ in $\kappa_j$. If $\bar p_{\kappa_j} = \bar 0$ in $\kappa_j$, reduction of a B\'{e}zout identity $a(x)p(x)+b(x)q(x) = 1_{k[x]}$ modulo $p_j$ gives $\bar b_{\kappa_j} \bar q_{\kappa_j} = 1_{\kappa_j}$. Thus $\bar q_{\kappa_j}$ is a unit in $\kappa_j$, and $\mathcal{C}_j$ is a zero ring. If $\bar p_{\kappa_j} \neq \bar 0$ in $\kappa_j$, then evaluation at $y = \bar q_{\kappa_j} / \bar p_{\kappa_j}$ induces an isomorphism $\mathcal{C}_j \cong \kappa_j$. In this case, the canonical quotient map $\varepsilon_j: \mathcal{D}_j \twoheadrightarrow \mathcal{C}_j$ becomes
  \[ \operatorname{ev}\!\!_j: \kappa_j[y] \longrightarrow \kappa_j, \quad v(y) \longmapsto v(\bar q_{\kappa_j} / \bar p_{\kappa_j}).\]
  Let
  \[ \varrho_j:\mathcal{D}_j \longrightarrow \kappa_j[y] \text{ and } \rho_j:\mathcal{C}_j \longrightarrow \kappa_j \]
  denote the above isomorphisms. Then
  \[ \rho_j\varepsilon_j=\operatorname{ev}\!\!_j\varrho_j.\]
  The constant-polynomial inclusion $\iota_j:\kappa_j\hookrightarrow\kappa_j[y]$ satisfies $\operatorname{ev}\!\!_j\iota_j=\operatorname{id}_{\kappa_j}$. Hence
  \[ \sigma_j=\varrho_j^{-1}\iota_j\rho_j: \mathcal{C}_j\longrightarrow\mathcal{D}_j \]
  is a ring section of $\varepsilon_j$, since
  \[ \varepsilon_j\sigma_j =\rho_j^{-1}\operatorname{ev}\!\!_j\varrho_j\varrho_j^{-1}\iota_j\rho_j =\operatorname{id}_{\mathcal{C}_j}. \]
  Therefore, the ordering above satisfies conditions (ii) and (iii) of Definition~\ref{def:admissible}. Hence the ordered list $(g, p_1,\ldots,p_s)$ is admissible.
 \end{proof}

\subsection{\texorpdfstring{The form $f(\theta)g(x,y)^N$}{The form f(theta) times g(x,y) to the power N}}\label{sec:common}

 In this subsection, $z$ denotes an indeterminate independent of $x$ and $y$. Let $F\in \mathcal{R}^{\ell\times m}$ have positive rank $r$. We now consider a more general form of the highest determinantal divisor, $d_r(F) \doteq f(\theta)g(x,y)^N$, where $f\in k[z]\setminus \{0\}$, $g\in \mathcal{R}$, $\theta\in \mathcal{R} \setminus k$ is fixed, and $N$ is a nonnegative integer. Here $f(\theta)$ is obtained from $f(z)$ by the substitution $z\mapsto\theta$.

 The following lemma constructs ring sections for the corresponding intersection quotients.

 \begin{lemma}\label{lem:parameter}
  Let $\theta,g\in \mathcal{R}$, and let $p\in k[z]$ be a monic irreducible polynomial. Set
  \[\kappa_p = k[z]/\langle p \rangle, \quad \mathcal{D}_p = \mathcal{R}/\langle p(\theta) \rangle, \quad  \mathcal{C}_p = \mathcal{R}/\langle g, p(\theta) \rangle,\]
  and suppose that $\mathcal{C}_p$ is a nonzero ring. Then the map
  \[ \alpha_p: \kappa_p \longrightarrow \mathcal{C}_p, \quad r(z)+\langle p \rangle \longmapsto r(\theta) + \langle g, p(\theta) \rangle\]
  is an isomorphism if and only if $\dim_k(\mathcal{C}_p) = \deg(p)$. When this equality holds, $\mathcal{C}_p$ is a field and the canonical quotient map $\varepsilon_p: \mathcal{D}_p  \twoheadrightarrow \mathcal{C}_p$ admits a ring section.
 \end{lemma}

 \begin{proof}
  If $r_1(z)-r_2(z) \in \langle p \rangle$, then $r_1(\theta)-r_2(\theta)\in \langle p(\theta) \rangle \subseteq \langle g, p(\theta) \rangle$. Thus $\alpha_p$ is well defined. Substitution preserves addition, multiplication, and constants, so $\alpha_p$ is a homomorphism and is $k$-linear. Since $\kappa_p$ is a field and $\mathcal{C}_p$ is a nonzero ring, this homomorphism is injective. Since $\dim_k(\kappa_p) = \deg(p)$, it is surjective if and only if $\dim_k(\mathcal{C}_p) = \deg(p)$.

  Define the following map
  \[\beta_p: \kappa_p \longrightarrow \mathcal{D}_p, \quad r(z)+\langle p \rangle \longmapsto r(\theta) + \langle p(\theta) \rangle.\]
  The same substitution argument shows that $\beta_p$ is a well-defined homomorphism. Moreover, the above two definitions of the maps yield $\varepsilon_p \beta_p = \alpha_p$. Since $\alpha_p$ is injective, so is $\beta_p$. Under the dimension hypothesis, $\alpha_p$ is an isomorphism, and hence
  \[ \sigma_p=\beta_p\alpha_p^{-1}:\mathcal{C}_p \longrightarrow\mathcal{D}_p\]
  is a ring section of $\varepsilon_p$, since
  \[ \varepsilon_p\sigma_p = \varepsilon_p \beta_p\alpha_p^{-1} = \alpha_p\alpha_p^{-1} =\operatorname{id}_{\mathcal{C}_p}.\]
 \end{proof}

\begin{corollary}\label{cor:parameter}
 Let $F\in \mathcal{R}^{\ell\times m}$ have rank $r$, where $1\leq r \leq \min\{\ell,m\}$. Let $\theta\in \mathcal{R}\setminus k$ and $f\in k[z]\setminus \{0\}$. Suppose that $\mathcal{D}_p = \mathcal{R} / \langle p(\theta) \rangle$ is a Euclidean domain for every monic irreducible factor $p$ of $f$. If $d_r(F) \doteq f(\theta)$, then $F\sim S_F$ if and only if $J_i(F) = \mathcal{R}$ for $i=1,\ldots,r$.

 In addition, let $g\in \mathcal{R} \setminus k$ be irreducible and suppose that $\mathcal{D} = \mathcal{R} / \langle g \rangle$ is a Euclidean domain. If for every monic irreducible factor $p$ of $f$, $\mathcal{C}_p = \mathcal{R}/\langle g, p(\theta) \rangle$ is a zero ring or $\dim_k(\mathcal{C}_p) = \deg(p)$, then the same equivalence holds whenever $d_r(F) \doteq f(\theta)g^N$, where $N$ is a nonnegative integer.
\end{corollary}

\begin{proof}
 Suppose first that $f\in k^\times$. For the first assertion, and for the second assertion when $N=0$, we have $d_r(F)=1$, whose support is empty and hence admissible. For the second assertion with $N>0$, we have $d_r(F)\doteq g^N$, and the list $(g)$ is admissible because $\mathcal{R}/\langle g\rangle$ is a Euclidean domain. Thus both assertions follow from Theorem~\ref{thm:main}.

 Now suppose that $f$ is nonconstant. Unique factorization in $k[z]$ gives
 \[ f = c \prod_{i=1}^{s}p_i^{e_i}, \quad c\in k^{\times}, ~ e_i \in \mathbb{Z}_{\geq 1},\]
 where $s\geq 1$, and $p_1,\ldots,p_s\in k[z]$ are distinct monic irreducible polynomials. Since $\theta\in \mathcal{R}\setminus k$, each $p_i(\theta)$ is a nonconstant polynomial in $\mathcal{R}$. As $\mathcal{D}_{p_i} = \mathcal{R} / \langle p_i(\theta) \rangle$ is a domain, $p_i(\theta)$ is irreducible in $\mathcal{R}$. For $i \neq j$, a B\'{e}zout identity
 \[a_i(z)p_i(z)+b_j(z)p_j(z) = 1_{k[z]}\]
 gives $a_i(\theta)p_i(\theta)+b_j(\theta)p_j(\theta) = 1_{\mathcal{R}}$. Thus $p_1(\theta),\ldots,p_s(\theta)\in \mathcal{R}$ are pairwise comaximal. In the ordering $(p_1(\theta),\ldots,p_s(\theta))$, every intersection quotient in Definition~\ref{def:admissible} is the zero ring, since all preceding factors are units modulo the current factor. Hence this ordering is admissible, and Theorem~\ref{thm:main} proves the first assertion.

 For the second assertion, it suffices to consider $N>0$, since $N=0$ gives the first assertion. None of the $p_i(\theta)$ is associated to $g$. Otherwise, $\mathcal{C}_{p_i} = \mathcal{D}$. However, $\mathcal{D}$ is nonzero and infinite dimensional over $k$: if $\deg_y(g) >0$, then $\langle g \rangle \cap k[x] = \{0\}$, so $k[x]$ embeds in $\mathcal{D}$; if $\deg_y(g) = 0$, then $k[y]$ embeds in $\mathcal{D}$. This contradicts the hypothesis on $\mathcal{C}_{p_i}$. Consider the ordered list
 \[(g, p_1(\theta),\ldots,p_s(\theta)).\]
 All its component quotients are Euclidean domains. Moreover, for each $j$ with $j=1,\ldots, s$, we have
 \[ \left\langle g\prod_{i=1}^{j-1}p_i(\theta),p_j(\theta)\right\rangle_{\mathcal{R}} =\langle g,p_j(\theta)\rangle_{\mathcal{R}}.\]
 If $\mathcal{C}_{p_j}$ is a nonzero ring, then Lemma~\ref{lem:parameter} shows that it is a field and the canonical quotient map $\varepsilon_{p_j}: \mathcal{D}_{p_j}  \twoheadrightarrow \mathcal{C}_{p_j}$ admits a ring section. Thus the list satisfies all three conditions of Definition~\ref{def:admissible}, and Theorem~\ref{thm:main} proves the second assertion.
\end{proof}

 Corollary~\ref{cor:parameter} recovers Corollary~\ref{App-FormOne-Coro-1} when $\theta = x$. Since the hypotheses of Corollary~\ref{cor:parameter} are preserved by polynomial automorphisms of $\mathcal{R}$ fixing $k$, it also covers every polynomial-coordinate image of the class in Corollary~\ref{App-FormOne-Coro-1}. The following example gives highest determinantal divisors satisfying the hypotheses of Corollary~\ref{cor:parameter} that cannot be transformed into the form in Corollary~\ref{App-FormOne-Coro-1} by any polynomial change of coordinates.

 \begin{example}\label{Speical-example-2}
  Let $h,f\in k[z] \setminus k$ and $\theta, g \in \mathcal{R}$ satisfy
  \[ e = \deg(h) \geq 2, \quad h(0)f(0) \neq 0, \quad \theta = xy, \quad g = h(xy)-x.\]
  Let $F\in \mathcal{R}^{\ell \times m}$ have rank $r$ and $d_r(F) \doteq f(\theta)g^N$, where $1\leq r \leq \min\{\ell,m\}$ and $N$ is a positive integer. Then $F\sim S_F$ if and only if $J_i(F) = \mathcal{R}$ for $i=1,\ldots,r$. Moreover, $g$ is irreducible and, for every polynomial coordinate system $(u,v)$ of $\mathcal{R}$ (i.e., every pair $(u,v)$ such that $\mathcal{R} = k[u,v]$), one has $\deg_u(g) \geq e$ and $\deg_v(g)\geq e$. Hence $d_r(F)$ cannot be expressed in the form considered in Corollary~\ref{App-FormOne-Coro-1} in any polynomial coordinate system.
 \end{example}

 \begin{proof}
  Put $\mathcal{D}= \mathcal{R}/\langle g \rangle$ and let $\bar x,\bar y$ denote the classes of $x,y$ in $\mathcal{D}$. Then $\bar \theta = \bar x \bar y$ and $h(\bar \theta) = \bar x$. Since $h(0) \neq 0$, we have $\gcd(h(z),z) = 1$. Then there exist $b_1,b_2\in k[z]$ such that $b_1(z)\, h(z)+b_2(z)\,z=1_{k[z]}$. Let $w = b_1(xy)+b_2(xy)\, y\in \mathcal{R}$. Then $\bar w = b_1(\bar \theta) + b_2(\bar \theta) \, \bar y \in \mathcal{D}$. It follows that
  \[ \bar w \, h(\bar \theta)  = b_1(\bar \theta)\, h(\bar \theta)  + b_2(\bar \theta) \, \bar y \, h(\bar \theta) = b_1(\bar \theta)\, h(\bar \theta)  + b_2(\bar \theta) \, \bar \theta =  1_{\mathcal{D}}. \]
  Consider the maps
  \[
    \begin{array}{lllll}
     \Phi:\mathcal{D} \longrightarrow k[z]_h, & & \quad a(\bar x,\bar y) \longmapsto a(h(z),\frac{z}{h(z)}), & & \quad a\in\mathcal{R};\\
     \Psi:k[z]_h \longrightarrow\mathcal{D},  & & \quad \frac{b(z)}{h(z)^j} \longmapsto b(\bar\theta)\, \bar w^j, & & \quad b\in k[z],~ j\in\mathbb{Z}_{\ge0}.
    \end{array}
  \]
  Suppose that $a_1(\bar x,\bar y) = a_2(\bar x,\bar y)$ for $a_1,a_2\in \mathcal{R}$. Then $a_1-a_2\in \langle g \rangle$. Since
  \[g\left(h(z),\frac{z}{h(z)}\right) = h(z) - h(z) = 0,\]
  we have $\Phi(a_1(\bar x,\bar y)) = \Phi(a_2(\bar x,\bar y))$. Then $\Phi$ is well defined. Since the substitution preserves addition, multiplication, and constants, $\Phi$ is a homomorphism. Suppose that there exist $b_3,b_4\in k[z]$ and $j_1,j_2\in \mathbb{Z}_{\ge0}$ such that $b_3/h^{j_1} = b_4/h^{j_2}$. Then $b_3h^{j_2} = b_4h^{j_1}$ in $k[z]$. Substituting $z = \bar \theta$ and multiplying both sides by $\bar w^{j_1+j_2}$, we obtain
  \[ b_3(\bar \theta)\, \bar w^{j_1} = b_4(\bar \theta)\, \bar w^{j_2}.\]
  Then $\Psi$ is well defined. The usual operations on fractions and the identity $\bar w \, h(\bar \theta)  = 1_{\mathcal{D}}$ show that $\Psi$ is a homomorphism. Since
  \[\Phi(\bar \theta) = z, \quad \Phi(\bar w) = b_1(z)+b_2(z)\, \frac{z}{h(z)} = h(z)^{-1},\]
  we have $\Phi\, \Psi = \operatorname{id}_{k[z]_h}$. Conversely, $\bar w \, \bar \theta = \bar w \, \bar x \, \bar y =  \bar w \, h(\bar \theta) \, \bar y = \bar y$ in $\mathcal{D}$, and hence
  \[ (\Psi \, \Phi)\, (a(\bar x, \bar y)) = \Psi \left( a\left( h(z), \frac{z}{h(z)}\right)\right) = a\left(\Psi(h(z)), \Psi\left(\frac{z}{h(z)}\right)\right) = a(h(\bar \theta), \bar \theta\, \bar w) = a(\bar x, \bar y).\]
  Thus $\mathcal{D} \cong k[z]_h$, which is a Euclidean domain by Proposition~\ref{App-FormOne-Prop-1}. Since $g$ is nonconstant and $\mathcal{D}$ is a domain, $g$ is irreducible.

  Fix a monic irreducible factor $p(z)\in k[z]$ of $f$, and set
  \[\kappa_p = k[z]/\langle p \rangle, \quad \bar z = z + \langle p \rangle \in \kappa_p, \quad \mathcal{D}_p= \mathcal{R}/\langle p(\theta) \rangle, \quad \mathcal{C}_p= \mathcal{R}/\langle g, p(\theta) \rangle.\]
  Because $f(0) \neq 0$, we have $\gcd(p,z)=1$. Hence $\bar z \neq \bar 0$ in the field $\kappa_p$. Let $\tau$ be an independent indeterminate over $\kappa_p$, and let $\bar x_p, \bar y_p$ denote the classes of $x,y$ in $\mathcal{D}_p$, and put $\bar{\theta}_p = \bar x_p \, \bar y_p$. Define the maps
  \[
  \begin{array}{lllll}
   \beta_p: \kappa_p \longrightarrow \mathcal{D}_p,&  & \quad b(\bar z) \longmapsto b(\bar \theta_p),&  & \quad b(z)\in k[z]; \\
   \Theta_p: \mathcal{D}_p \longrightarrow \kappa_p[\tau, \tau^{-1}],&  & \quad a(\bar x_p, \bar y_p)  \longmapsto a(\tau, \bar z\, \tau^{-1}),&  & \quad a\in \mathcal{R}.
  \end{array}
  \]
  Since $p(\bar \theta_p)=\bar{0}$ in $\mathcal D_p$ and $p(\tau\bar z\tau^{-1})=p(\bar z)=\bar{0}$ in $\kappa_p[\tau,\tau^{-1}]$, both maps are well defined. They are homomorphisms because substitution preserves addition, multiplication, and the identity element. For every $c=b(\bar z)\in\kappa_p$ with $b\in k[z]$, we have
  \[ \Theta_p\beta_p(c) =\Theta_p\bigl(b(\bar \theta_p)\bigr) =b(\tau\, \bar z\, \tau^{-1}) =b(\bar z)=c  \text{ in }\kappa_p[\tau,\tau^{-1}].\]
  Thus $\Theta_p\beta_p$ is the inclusion of constant Laurent polynomials, and $\beta_p$ is injective. Moreover, it follows from $\bar z\ne \bar{0}$ that
  \[ \bar x_p\bigl(\beta_p(\bar z^{-1}) \bar y_p\bigr) = \beta_p(\bar z^{-1})\bar \theta_p = \beta_p(\bar z^{-1}\bar z) = 1_{\mathcal D_p}. \]
  Thus $\bar x_p$ is a unit in $\mathcal D_p$, with inverse $\beta_p(\bar z^{-1})\bar y_p$. Define the map
  \[ \eta_p:\kappa_p[\tau,\tau^{-1}]\longrightarrow\mathcal{D}_p,\quad \sum_{j\in\mathbb{Z}}c_j\tau^j\longmapsto \sum_{j\in\mathbb{Z}}\beta_p(c_j)\bar x_p^j, \]
  where only finitely many $c_j\in \kappa_p$ are nonzero and $\bar x_p^{-1}=\beta_p(\bar z^{-1}) \bar y_p$. The uniqueness of the Laurent expansion ensures that $\eta_p$ is well defined. Since $\beta_p$ is a homomorphism and $\bar x_p^{i+j}=\bar x_p^i \, \bar x_p^j$ for all $i,j\in\mathbb Z$, the map $\eta_p$ preserves addition, multiplication, and the identity element. Thus $\eta_p$ is a homomorphism. Since $\Theta_p\beta_p(c)=c$ for every $c\in\kappa_p$ and $\Theta_p(\bar x_p)=\tau$, the definition of $\eta_p$ gives $\Theta_p\eta_p=\operatorname{id}_{\kappa_p[\tau,\tau^{-1}]}$. Conversely, $\eta_p\Theta_p$ fixes $k$, and
  \[ \eta_p\Theta_p(\bar x_p) = \eta_p(\tau) = \bar x_p, \quad \eta_p\Theta_p(\bar y_p) =\eta_p(\bar z\tau^{-1}) =\beta_p(\bar z)\bar x_p^{-1} =\bar \theta_p \bar x_p^{-1} = \bar y_p. \]
  Since $\mathcal D_p$ is generated by $\bar x_p$ and $\bar y_p$ over $k$, we obtain $\eta_p\Theta_p=\operatorname{id}_{\mathcal D_p}$. Thus $\Theta_p$ is an isomorphism with inverse $\eta_p$. Therefore, $\mathcal{D}_p \cong \kappa_p[\tau, \tau^{-1}]$. Since $\kappa_p[\tau, \tau^{-1}] = \kappa_p[\tau]_{\tau}$, it follows from Proposition~\ref{App-FormOne-Prop-1} that $\mathcal{D}_p$ is a Euclidean domain.

  For the class $\bar g_p=g+\langle p(\theta)\rangle\in\mathcal D_p$, we have
  \[ \Theta_p(\bar g_p) = \Theta_p\bigl(h(\bar \theta_p)- \bar x_p\bigr) =h(\bar z)-\tau. \]
  Then
  \[ \mathcal{C}_p= \mathcal{R}/\langle g, p(\theta) \rangle \cong \mathcal{D}_p / \langle \bar g_p \rangle \cong \kappa_p[\tau, \tau^{-1}] / \langle h(\bar z)-\tau \rangle. \]
  If $p\mid h$, then $h(\bar z) = \bar 0$, and $-\tau$ is a unit in the Laurent polynomial ring. Thus $\mathcal{C}_p$ is a zero ring. Now suppose that $p\nmid h$. Then $h(\bar z)\ne \bar 0$ in the field $\kappa_p$, so evaluation at $\tau=h(\bar z)$ defines a homomorphism
  \[ \operatorname{ev}\!\!_p:\kappa_p[\tau,\tau^{-1}] \longrightarrow\kappa_p, \quad q(\tau)\longmapsto q(h(\bar z)), \quad q\in \kappa_p[\tau,\tau^{-1}]. \]
  Since $\operatorname{ev}\!\!_p$ fixes $\kappa_p$, it is surjective. Let $q\in\ker(\operatorname{ev}\!\!_p)$. Since $q\in \kappa_p[\tau,\tau^{-1}]$, we may write $q(\tau)=\tau^{-j_{N'}}q_0(\tau)$ for some $j_{N'} \in \mathbb{Z}_{\ge0}$ and $q_0\in \kappa_p[\tau]$. Then
  \[ \operatorname{ev}\!\!_p(q) = h(\bar z)^{-j_{N'}}q_0(h(\bar z)). \]
  Since $h(\bar z)\neq \bar 0$, it follows from $q\in\ker(\operatorname{ev}\!\!_p)$ that $q_0(h(\bar z))= \bar 0$. Division with remainder in $\kappa_p[\tau]$ gives $q_0(\tau)=q_1(\tau) (h(\bar z) - \tau)$ for some $q_1\in\kappa_p[\tau]$. Hence
  \[ q(\tau)=\tau^{-j_{N'}}q_1(\tau) (h(\bar z) - \tau) \in \langle h(\bar z) - \tau \rangle \quad \text{ in }\kappa_p[\tau,\tau^{-1}]. \]
  The reverse inclusion follows from $\operatorname{ev}\!\!_p(h(\bar z) - \tau)= \bar 0$. Therefore,
  \[ \ker(\operatorname{ev}\!\!_p) = \langle h(\bar z) - \tau \rangle. \]
  Since $\Theta_p$ is an isomorphism and $\operatorname{ev}\!\!_p$ is surjective, the composite $\operatorname{ev}\!\!_p\,\Theta_p$ is surjective and sends $\bar x_p$ to $h(\bar z)$ and $\bar y_p$ to $\bar z/h(\bar z)$. Moreover, it follows from $\Theta_p(\bar g_p)=h(\bar z)-\tau$ that
  \[ \ker(\operatorname{ev}\!\!_p\,\Theta_p)=\Theta_p^{-1}\bigl(\ker(\operatorname{ev}\!\!_p)\bigr)=\Theta_p^{-1}\bigl(\langle\Theta_p(\bar g_p)\rangle\bigr)=\langle \bar g_p\rangle.\]
  For $a\in\mathcal R$, write $a_{\mathcal C_p} = a + \langle g,p(\theta)\rangle$. Since $\mathcal C_p\cong\mathcal D_p/\langle \bar g_p\rangle$, the first isomorphism theorem shows that $\operatorname{ev}\!\!_p\,\Theta_p$ induces an isomorphism
  \[ \rho_p:\mathcal C_p\longrightarrow\kappa_p, \quad a_{\mathcal C_p}\longmapsto a\left(h(\bar z),\frac{\bar z}{h(\bar z)}\right). \]
  Since $\rho_p$ fixes $k$, it is $k$-linear, and hence
  \[ \dim_k(\mathcal C_p)=\dim_k(\kappa_p)=\deg (p).\]
  Let $\alpha_p:\kappa_p\to\mathcal C_p$ be the homomorphism in Lemma~\ref{lem:parameter}. Then $\alpha_p$ is an isomorphism. For every $b\in k[z]$, the definition of $\rho_p$ gives
  \[ \rho_p\alpha_p(b(\bar z)) =\rho_p\bigl(b(\theta)+\langle g,p(\theta)\rangle\bigr) =b(\bar z). \]
  Thus $\rho_p\alpha_p=\operatorname{id}_{\kappa_p}$, and hence $\alpha_p^{-1}=\rho_p$. Let $\varepsilon_p:\mathcal D_p\twoheadrightarrow\mathcal C_p$ be the canonical quotient map. Then the construction in Lemma~\ref{lem:parameter} gives a ring section
  \[ \sigma_p=\beta_p\alpha_p^{-1}=\beta_p\rho_p: \mathcal C_p\longrightarrow\mathcal D_p \]
  of $\varepsilon_p$. Therefore, it follows from Corollary~\ref{cor:parameter} that $F\sim S_F$ if and only if $J_i(F) = \mathcal{R}$ for $i=1,\ldots,r$.

  Let $(u,v)$ be any polynomial coordinate system, so that $\mathcal R=k[u,v]$. We first prove that $\deg_u g\ge e$ and $\deg_v g\ge e$, and then use these inequalities to establish the final assertion. Since $x,y\in k[u,v]$, there exist two polynomials $\pi_1,\pi_2\in k[u,v]$ such that $x=\pi_1(u,v)$ and $y=\pi_2(u,v)$. Then in $k[u,v]$ we have
  \[ g = h(\pi_1\pi_2) - \pi_1, \quad d_r(F) \doteq f(\pi_1\pi_2)(h(\pi_1\pi_2) - \pi_1)^N.\]
  Viewing $\pi_1,\pi_2$ as polynomials in $v$ over $k[u]$, put $\gamma_1 = \deg_v(\pi_1)$ and $\gamma_2 = \deg_v(\pi_2)$. Then $\gamma_1+\gamma_2>0$. Indeed, if $\gamma_1 = \gamma_2 = 0$, then $\pi_1,\pi_2\in k[u]$, which would imply $k[\pi_1,\pi_2] \subseteq k[u]$, contradicting $k[\pi_1,\pi_2] = k[u,v]$. Since $k[u]$ is a domain, $\deg_v(\pi_1\pi_2) = \gamma_1+\gamma_2$. Furthermore, it follows from $e\geq 2$ and $\gamma_1+\gamma_2>0$ that
  \[\deg_v(h(\pi_1\pi_2)) = e(\gamma_1+\gamma_2) > \gamma_1.\]
  Thus, subtracting $\pi_1$ does not cancel the leading $v$-term of $h(\pi_1\pi_2)$, and
  \[ \deg_v(g) = \deg_v(h(\pi_1\pi_2) - \pi_1) =  e(\gamma_1+\gamma_2) \geq e.\]
  Interchanging $u$ and $v$ gives $\deg_u(g)\geq e$. Suppose, for contradiction, that $d_r(F)$ takes the form stated in Corollary~\ref{App-FormOne-Coro-1} with respect to the coordinate system $(u,v)$, namely
  \[ d_r(F) \doteq \tilde{f}(u) (\tilde{p}(u)v - \tilde{q}(u))^{N_1}, \quad N_1\in \mathbb{Z}_{\ge 0},\]
  where $\tilde{f}\in k[u]\setminus \{0\}$ and $\tilde{p},\tilde{q}\in k[u]$ are coprime. Since $g$ is irreducible in $\mathcal R=k[u,v]$, it divides either $\tilde f(u)$ or $\tilde p(u)v-\tilde q(u)$. Comparing $v$-degrees then gives $\deg_v(g) \leq 1$, contradicting $\deg_v(g)\geq e \geq 2$. Since $(u,v)$ was an arbitrary polynomial coordinate system of $\mathcal R$, the final assertion follows.
 \end{proof}

 As a special case, take
 \[ f(z)=\prod_{i=1}^{s}(z-\lambda_i)^{e_i}, \quad h(z)=z^e+1, \]
 where $s\ge1$, $e\ge2$, $e_i\ge1$ are integers and the $\lambda_i\in k^\times$ are distinct. The conclusions of Example~\ref{Speical-example-2} apply to every polynomial matrix $F \in \mathcal{R}^{\ell \times m}$ of rank $r\ge1$ satisfying
 \[d_r(F) \doteq \left(\prod_{i=1}^{s}(xy - \lambda_i)^{e_i}\right) ((xy)^e+1-x)^N, \quad N \geq 1.\]

\subsection{\texorpdfstring{Products with factors $x(h(y)-\lambda_i)-1$}{Products with factors x(h(y)-lambda(i))-1}}\label{sec:third-app}

 We now give a family of admissible supports that includes examples outside the scope of Corollary~\ref{cor:parameter}.

 \begin{theorem}\label{App-third-theorem}
  Let $h(z)\in k[z] \setminus k$, let $s\geq 1$, and choose distinct $\lambda_1,\ldots,\lambda_s\in k$ with $h(0) \neq \lambda_i$ for each $i$. Set
  \[ g_i(x,y) = x(h(y) - \lambda_i)-1, \quad 1 \leq i \leq s.\]
  Let $F\in \mathcal{R}^{\ell \times m}$ have rank $r$, where $1\leq r \leq \min\{\ell, m\}$. Suppose that
  \[ d_r(F) \doteq x^{\gamma_1}y^{\gamma_2}\prod_{i=1}^{s}g_i^{e_i},\]
  where $\gamma_1,\gamma_2,e_1,\ldots,e_s$ are nonnegative integers. Then $F\sim S_F$ if and only if $J_i(F) = \mathcal{R}$ for $i=1,\ldots,r$. If $\gamma_1,\gamma_2 >0$ and at least one $e_i$ is positive, then $d_r(F)$ admits no representation satisfying the hypotheses of Corollary~\ref{cor:parameter}, even after a polynomial change of coordinates.
 \end{theorem}

 \begin{proof}
  For each $i$, put $\mathcal{D}_i = \mathcal{R} / \langle g_i \rangle$ and write $\bar a_i = a + \langle g_i \rangle \in \mathcal{D}_i$ for $a\in \mathcal{R}$. Substitution defines a homomorphism
  \[ \Theta_i: \mathcal{D}_i \longrightarrow  k[z]_{h(z)-\lambda_i}, \quad \bar a_i = a(\bar x_i, \bar y_i) \longmapsto a\left((h(z)-\lambda_i)^{-1}, z\right).\]
  In $\mathcal{D}_i$, the relation $\bar x_i (h(\bar y_i) - \bar \lambda_i) = 1_{\mathcal{D}_i}$ shows that $h(\bar y_i) - \bar \lambda_i$ is invertible. Hence substitution $z \mapsto \bar y_i$ extends to the homomorphism
  \[\Psi_i: k[z]_{h(z)-\lambda_i} \longrightarrow \mathcal{D}_i, \quad \frac{b(z)}{(h(z) - \lambda_i)^j} \longmapsto b(\bar y_i)\bar x_i^j, \quad b\in k[z], ~ j \in \mathbb{Z}_{\ge0}.\]
  The compositions $\Psi_i\Theta_i$ and $\Theta_i \Psi_i$ fix $\bar x_i, \bar y_i$ and $z, (h(z)-\lambda_i)^{-1}$, respectively. Thus $\Theta_i$ is an isomorphism. It follows from Proposition~\ref{App-FormOne-Prop-1} that $\mathcal{D}_i$ is a Euclidean domain. Moreover, $g_i$ is irreducible.

  Since $(h(y)-\lambda_i)x-g_i = 1$, we have $\langle x, g_i \rangle_{\mathcal{R}} = \mathcal{R}$ for $i = 1,\ldots,s$. For distinct indices $i$ and $j$, the identity
  \[ \frac{h(y)-\lambda_j}{\lambda_j - \lambda_i} g_i + \frac{\lambda_i - h(y)}{\lambda_j - \lambda_i} g_j = 1 \]
  shows that $\langle g_i, g_j \rangle_{\mathcal{R}} = \mathcal{R}$. Moreover, the equality $g_i(x,0) = x(h(0) - \lambda_i) - 1 \neq 0$ implies that $y\nmid g_i$. Thus, $x,y,g_1,\ldots,g_s$ are pairwise nonassociate irreducibles. Since $\mathcal{R} / \langle x \rangle \cong k[y]$ and $\mathcal{R} / \langle y \rangle \cong k[x]$, the two quotients are Euclidean domains.

  We now order the irreducible factors that actually occur in $d_r(F)$. If $\gamma_2 = 0$, then $x,g_1,\ldots,g_s$ are pairwise comaximal. Every successive intersection quotient is zero, so any ordering of these factors is admissible. Suppose that $\gamma_2 > 0$. Use the ordering
  \[ (y,x,g_1,\ldots,g_s),\]
  omitting $x$ if $\gamma_1 = 0$ and each $g_i$ with $e_i = 0$. If $x$ occurs, then the canonical quotient map from $\mathcal{R} / \langle x \rangle$ to $\mathcal{R} / \langle y, x \rangle$ is evaluation at $y=0$, with the constant-polynomial inclusion as a ring section. For each remaining $g_i$, let $q_i$ be the product of its preceding factors in this ordering. Since $\langle x, g_i \rangle_{\mathcal{R}} = \mathcal{R}$ and $\langle g_j, g_i \rangle_{\mathcal{R}} = \mathcal{R}$ for all $j<i$, it follows that
  \[ \langle q_i, g_i \rangle_{\mathcal{R}} = \langle y, g_i \rangle_{\mathcal{R}} = \left\langle y, x - (h(0)-\lambda_i)^{-1} \right\rangle_{\mathcal{R}}.\]
  Let $\mathcal{C}_i = \mathcal{R} / \langle q_i, g_i \rangle$. Evaluation induces the isomorphism
  \[ \rho_i: \mathcal{C}_i \longrightarrow k, \quad a(x,y)+\langle q_i, g_i \rangle  \longmapsto  a((h(0)-\lambda_i)^{-1}, 0).\]
  Composing $\rho_i$ with the inclusion of constants $k \hookrightarrow \mathcal D_i$ gives the homomorphism
  \[ \sigma_i:\mathcal C_i\longrightarrow\mathcal D_i, \quad a(x,y)+\langle q_i, g_i \rangle \longmapsto a((h(0)-\lambda_i)^{-1}, 0)  \cdot1_{\mathcal D_i}. \]
  Let $\varepsilon_i : \mathcal{D}_i \twoheadrightarrow \mathcal{C}_i$ be the canonical quotient map. Since $\rho_i\varepsilon_i$ fixes constants, we have $\rho_i\varepsilon_i\sigma_i=\rho_i$. The injectivity of $\rho_i$ then gives $\varepsilon_i\sigma_i=\operatorname{id}_{\mathcal C_i}$, so $\sigma_i$ is a ring section of $\varepsilon_i$. Thus the ordering is admissible, and the first assertion follows from Theorem~\ref{thm:main}.

  For the final assertion, assume that $\gamma_1,\gamma_2>0$ and $e_i>0$ for at least one $i$. Hence $x,y$ and at least one $g_i$ occur in $d_r(F)$. For the sake of contradiction, suppose that
  \[ d_r(F) \doteq f(\theta)g^N \]
  satisfies the hypotheses of Corollary~\ref{cor:parameter}, where $\theta\in \mathcal{R}\setminus k$, $f(z)\in k[z] \setminus \{0\}$, $g \in \mathcal{R}\setminus k$ is irreducible, and $N \in \mathbb{Z}_{\ge 0}$. If $f$ is constant, then $d_r(F) \doteq g^N$ when $N>0$ and $d_r(F) = 1$ when $N=0$, both incompatible with $xy \mid d_r(F)$. Hence $f$ is nonconstant. As shown in the proof of Corollary~\ref{cor:parameter}, $p_i(\theta)\in \mathcal{R}$ is irreducible for every monic irreducible factor $p_i(z)$ of $f(z)$. Furthermore, $p_i(\theta)$ and $p_j(\theta)$ are comaximal for any $i \neq j$. Since $\langle x,y\rangle_{\mathcal{R}} \neq \mathcal R$, the irreducible factors $x$ and $y$ cannot both divide $f(\theta)$. Given that $xy\mid d_r(F)$, unique factorization implies that $N > 0$ and that $g$ is associated to either $x$ or $y$. If $g$ is associated to $x$, then $y$ and $g_i$ both divide $f(\theta)$, contradicting their required comaximality. Indeed, $\langle y, g_i \rangle_{\mathcal{R}} \neq \mathcal{R}$. Hence $g$ is associated to $y$. It follows that $p_{j'}(\theta) \doteq x$ for some monic irreducible factor $p_{j'}(z)$ of $f(z)$. Taking total degrees gives
  \[\deg(p_{j'})\, \deg(\theta) = 1.\]
  Then both degrees are one. Since $p_{j'}(z)$ is monic irreducible, we have $p_{j'}(z) = z - \mu$ for some $\mu \in k$, and consequently $\theta = \lambda x + \mu$ with $\lambda \in k^{\times}$. This implies that $f(\theta)\in k[x]$. However, since $g_i \mid f(\theta)$ with $\deg_y(g_i) = \deg(h) \geq 1$, this leads to a contradiction. Finally, since the hypotheses of Corollary~\ref{cor:parameter} are preserved under $k$-automorphisms of $\mathcal R$, a representation satisfying these hypotheses after a polynomial coordinate change would yield one in the original coordinates upon applying the inverse automorphism. This would contradict what we have just proved.
 \end{proof}

 As a special case, take $k = \mathbb{Q}$, $h(z) = z^3$, $s=2$, and $(\lambda_1,\lambda_2) = (1,2)$. Then the conclusions of Theorem~\ref{App-third-theorem} apply whenever
 \[ d_r(F) \doteq x^{\gamma_1} y ^{\gamma_2} (x(y^3 -1)-1)^{e_1} (x(y^3 - 2) - 1)^{e_2}, \quad \gamma_1,\gamma_2,e_1,e_2\in \mathbb{Z}_{\geq 1}. \]

\section{Concluding remarks}\label{sec:conclusion}

 In this paper, we have proved Frost and Storey's assertion for bivariate polynomial matrices whose highest determinantal divisors have admissible support. Once an admissible ordering has been found for the distinct irreducible factors of a highest determinantal divisor, Theorem~\ref{thm:main} applies to every matrix with that support, for all positive multiplicities. For a matrix $F\in \mathcal{R}^{\ell\times m}$ of rank $r \geq 1$, it remains to test whether $J_i(F)=\mathcal{R}$ for each $i=1,\ldots,r$. Over a field with effective arithmetic, each of these conditions can be checked by computing the reduced Gr\"{o}bner basis of $J_i(F)$ and testing whether it is $\{1\}$.

 Condition (ii) of Definition~\ref{def:admissible} requires each quotient ring $\mathcal{C}_j$ to be either the zero ring or a field. A direction for further study is to determine under what hypotheses the main theorem can be extended when this condition fails. Such an extension would also require reconsidering the ring section condition used to combine compatible elementary row operations.

\section*{Acknowledgments}

 This work was supported by the National Natural Science Foundation of China under Grant Nos. 12671566 and 12171469.

\section*{Conflict of interest}

 The authors declare that they have no conflicts of interest.

\section*{Declaration of AI use}

 The main ideas and proof strategies of this paper were developed by the authors. During the preparation of this manuscript, the authors used ChatGPT-6 Astra for bibliographic assistance and for language checking and polishing. In particular, the tool pointed out that the result stated in Lemma~\ref{lem:SL} of this paper had already appeared as an exercise in Chapter~III of reference~\cite{Weibel2013}. The authors have reviewed and verified all AI-assisted output and take full responsibility for the accuracy, integrity, and originality of the entire manuscript.


\end{document}